\documentclass[12pt,a4paper]{article}
\usepackage{amssymb,amsmath}
\usepackage{datetime2}
\usepackage{hyperref}
\usepackage{amsthm}
\usepackage{ulem}
\newtheorem*{theorem}{Theorem}
\usepackage{chngcntr}
\usepackage{color}
\usepackage{graphicx}
\usepackage[dvipsnames]{xcolor}
\usepackage[symbol]{footmisc}
\usepackage[english,ngerman]{babel}
\usepackage[top=2.0cm,bottom=2.0cm,left=2.0cm,right=2.0cm]{geometry}

\begin{document}

\today\;\;--\;\;\DTMcurrenttime

\begin{center}
\LARGE{\textbf{
An easy iterative method for highly accurate Computation of Arctangents and Number Pi
}}
\[\]
Ein einfaches Iterationsverfahren zur Berechnung des Arkustangens und der Kreiszahl Pi
\[\]
\[\]
\large
{Alois Schiessl}
\footnote[1]{\,\;E-Mail: \texttt{aloisschiessl@posteo.de}}
\centerline{ }
\centerline{\today}
%\centerline{}
%\textcolor{blue}{\DTMcurrenttime}

\end{center}
%\centerline{}
\selectlanguage{english}
\[\]
\[\]
\[\]
\begin{abstract}
In our earlier publication we have reported a generalized series expansion of the real Arctangent, which is parametrized by a natural number $M$. In this work, we describe how an easy iterative method can be derived from the series representation. This procedure works out $N$ steps and can be used effectively for highly accurate calculations of the real arctangent. Sample computations are presented to illustrate that even with relatively small values of the integers $M$ and $N$ the value of $\arctan\left(x\right)$ can be computed with high accuracy. The computation of $\pi$ to at least one million decimal places (with Maple code) is presented in detail.
\[\]
\[\textbf{Zusammenfassung}\]
In einer früheren Veröffentlichung haben wir eine neue rationale Darstellung der reellen Arkustangensfunktion vorgestellt, die durch eine natürliche Zahl $M$ parametrisiert ist. In der vorliegenden Arbeit beschreiben wir, wie sich aus der Reihenentwicklung ein einfaches iteratives Verfahren ableiten lässt. Dieses Verfahren arbeitet mit $N$ Iterations-Schritten und lässt sich effektiv für hochgenaue Berechnungen des reellen Arkustangens verwenden. Die Berechnung der Kreiszahl $\pi$ auf mindestens eine Million Dezimalstellen (einschließlich des verwendeten Maple Code) wird ausführlich dargestellt.
\[\text{Deutsche Version ab Seite 21}\]
\end{abstract}
\selectlanguage{english}
\section{\texorpdfstring{Introduction and main result}{}}
We refer to our previous work \cite{AS} and summarise its findings.
$\\ $
$\\ $
We define the real interval
\[I=\{x\in\mathbb{R}\,|\, 1-\sqrt{2}< x<1+\sqrt{2}\}\]
Let $x\in I$ and $M\in \mathbb{N}$. Then, the following statement holds
\begin{align*}
&\arctan\left(x\right)=\sum_{k=0}^{\infty}
\left(\left(\frac{-4\,x^4}{\left(x+1\right)^4}\right)^M\right)^{k}
\left(\sum_{\ell=0}^{M-1}\left(\frac{-4\,x^4}{\left(x+1\right)^4}\right)^{\ell}
\right.\times
\\
&\Biggl.
\left(
 \frac{1}{{4\,k\,M}+4\,\ell+1}\left(\frac{x}{x+1}\right)
+\frac{2}{{4\,k\,M}+4\,\ell+2}\left(\frac{x}{x+1}\right)^2
+\frac{2}{{4\,k\,M}+4\,\ell+3}\left(\frac{x}{x+1}\right)^3
\right)
\Biggr).
\end{align*}
$\\ $
Let $x\in I$ and $M\in \mathbb{N}$. The following statements also hold
\[
\left|\left(\frac{-4\,x^{\,4}}{\left(x+1\right)^{4}}\right)^M\right|<1\;;\;
\left|\frac{-4\,x^{\,4}}{\left(x+1\right)^{4}}\right|<1\;;\;
\left|\frac {x}{x+1}\right|<1\;;\;
\left|2\,\left(\frac {x}{x+1}\right)^2\right|<1\;;\;
\left|2\,\left(\frac {x}{x+1}\right)^3\right|<1\,.
\]
$\\ $
In this paper, we consider the practical calculation of approximate values for $\arctan\left(x\right)$ using the sum given above. Since we cannot calculate an infinite sum, we define two adjacent partial sums for $n\geq 1$. Let the first be
\begin{align*}
&s_{n-1}=\sum_{k=0}^{n-1}
\left(\left(\frac{-4\,x^4}{\left(x+1\right)^4}\right)^M\right)^{k}
\left(\sum_{\ell=0}^{M-1}\left(\frac{-4\,x^4}{\left(x+1\right)^4}\right)^{\ell}
\right.\times
\\
&\Biggl.
\left(
 \frac{1}{{4\,k\,M}+4\,\ell+1}\left(\frac{x}{x+1}\right)
+\frac{2}{{4\,k\,M}+4\,\ell+2}\left(\frac{x}{x+1}\right)^2
+\frac{2}{{4\,k\,M}+4\,\ell+3}\left(\frac{x}{x+1}\right)^3
\right)
\Biggr).
\end{align*}
The following partial sum has one more term
\begin{align*}
&s_{n}=\sum_{k=0}^{n}
\left(\left(\frac{-4\,x^4}{\left(x+1\right)^4}\right)^M\right)^{k}
\left(\sum_{\ell=0}^{M-1}\left(\frac{-4\,x^4}{\left(x+1\right)^4}\right)^{\ell}
\right.\times
\\
&\Biggl.
\left(
 \frac{1}{{4\,k\,M}+4\,\ell+1}\left(\frac{x}{x+1}\right)
+\frac{2}{{4\,k\,M}+4\,\ell+2}\left(\frac{x}{x+1}\right)^2
+\frac{2}{{4\,k\,M}+4\,\ell+3}\left(\frac{x}{x+1}\right)^3
\right)
\Biggr).
\end{align*}
Of course, it would now be desirable, given $x\in I$ and $M \in \mathbb{N}$, to find an $N \in \mathbb{N}$ such that the following statement holds:
\[|s_{N} - s_{N-1}| < \epsilon\,.\]
The following theorem provides informations on $M$ and $N$
\begin{theorem}
$\\ $
Let $x\in I$ and $\epsilon > 0$. Let $M \in \mathbb{N}$ and $N \in \mathbb{N}$ satisfying
\[\left(\left|\frac{-4\,x^4}{\left(x+1\right)^4}\right|^M\right)^N<\epsilon\,.\]
Let
\begin{align*}
&s_{N}=\sum_{k=0}^{N}
\left(\left(\frac{-4\,x^4}{\left(x+1\right)^4}\right)^M\right)^{k}
\left(\sum_{\ell=0}^{M-1}\left(\frac{-4\,x^4}{\left(x+1\right)^4}\right)^{\ell}
\right.\times
\\
&\Biggl.
\left(
 \frac{1}{{4\,k\,M}+4\,\ell+1}\left(\frac{x}{x+1}\right)
+\frac{2}{{4\,k\,M}+4\,\ell+2}\left(\frac{x}{x+1}\right)^2
+\frac{2}{{4\,k\,M}+4\,\ell+3}\left(\frac{x}{x+1}\right)^3
\right)
\Biggr);
\end{align*}
\begin{align*}
&s_{N-1}=\sum_{k=0}^{N-1}
\left(\left(\frac{-4\,x^4}{\left(x+1\right)^4}\right)^M\right)^{k}
\left(\sum_{\ell=0}^{M-1}\left(\frac{-4\,x^4}{\left(x+1\right)^4}\right)^{\ell}
\right.\times
\\
&\Biggl.
\left(
 \frac{1}{{4\,k\,M}+4\,\ell+1}\left(\frac{x}{x+1}\right)
+\frac{2}{{4\,k\,M}+4\,\ell+2}\left(\frac{x}{x+1}\right)^2
+\frac{2}{{4\,k\,M}+4\,\ell+3}\left(\frac{x}{x+1}\right)^3
\right)
\Biggr)\,.
\end{align*}
Then the following statement holds
\begin{align*}
\left|s_N-s_{N-1}\right|<\epsilon\,.
\end{align*}
\end{theorem}
$\\ $
\underline{First, we’ll simplify the notation.}
$\\ $
We note that the following values do not change during the calculation
\[
\left(\frac{-4\,x^{\,4}}{\left(x+1\right)^{4}}\right)^M;\quad
\frac{-4\,x^{\,4}}{\left(x+1\right)^{4}}\;;\quad
\frac {x}{x+1}\;;\quad
2\,\left(\frac {x}{x+1}\right)^2\;;\quad
2\,\left(\frac {x}{x+1}\right)^3.
\]
It is therefore advisable to introduce new variables for this purpose and to calculate them in advance. We denote them by
\[
p=\left(\frac{-4\,x^{\,4}}{\left(x+1\right)^{4}}\right)^M;\;
q=\frac{-4\,x^{\,4}}{\left(x+1\right)^{4}}\;;\;
u=\frac {x}{x+1}\;;\;
v=2\,\left(\frac {x}{x+1}\right)^2\;;\;
w=2\,\left(\frac {x}{x+1}\right)^3.
\]
We will be using this abbreviated form from now on.
The rather lengthy description
\begin{align*}
&\arctan\left(x\right)=\sum_{k=0}^{\infty}
\left(\left(\frac{-4\,x^4}{\left(x+1\right)^4}\right)^M\right)^{k}
\left(\sum_{\ell=0}^{M-1}\left(\frac{-4\,x^4}{\left(x+1\right)^4}\right)^{\ell}
\right.\times
\\
&\Biggl.
\left(
 \frac{1}{{4\,k\,M}+4\,\ell+1}\left(\frac{x}{x+1}\right)
+\frac{2}{{4\,k\,M}+4\,\ell+2}\left(\frac{x}{x+1}\right)^2
+\frac{2}{{4\,k\,M}+4\,\ell+3}\left(\frac{x}{x+1}\right)^3
\right)
\Biggr).
\end{align*}
then simplifies to
\begin{align*}
\arctan\left(x\right)
=\sum_{k=0}^{\infty }
p^k
\Biggl(
\sum_{\ell=0}^{M-1}q^{\ell}
\left(
 \frac{u}{4\,k\,M+4\,\ell+1}
+\frac{v}{4\,k\,M+4\,\ell+2}
+\frac{w}{4\,k\,M+4\,\ell+3}
\right)
\Biggr)
\end{align*}
The partial sums can then be written succinctly as
\begin{align*}
s_N
=\sum_{k=0}^{N}
p^k
\Biggl(
\sum_{\ell=0}^{M-1}q^{\ell}
\left(
 \frac{u}{4\,k\,M+4\,\ell+1}
+\frac{v}{4\,k\,M+4\,\ell+2}
+\frac{w}{4\,k\,M+4\,\ell+3}
\right)
\Biggr)
\end{align*}
\begin{align*}
s_{N-1}
=\sum_{k=0}^{N-1}
p^k
\Biggl(
\sum_{\ell=0}^{M-1}q^{\ell}
\left(
 \frac{u}{4\,k\,M+4\,\ell+1}
+\frac{v}{4\,k\,M+4\,\ell+2}
+\frac{w}{4\,k\,M+4\,\ell+3}
\right)
\Biggr)
\end{align*}
\subsection{\texorpdfstring{Proof of the theorem}{}}
Now let’s move on to the proof.
First calculating the difference
\begin{align*}
s_{N}-s_{N-1}
&=\sum_{k=0}^{N}p^{k}\left(\sum_{\ell=0}^{M-1}{q}^{\ell}
\left(
 \frac{u}{4\,k\,M+4\,\ell+1}
+\frac{v}{4\,k\,M+4\,\ell+2}
+\frac{w}{4\,k\,M+4\,\ell+3}
\right)
\right)
\\
&-\sum_{k=0}^{N-1}p^{k}\left(\sum_{\ell=0}^{M-1}{q}^{\ell}
\left(
 \frac{u}{4\,k\,M+4\,\ell+1}
+\frac{v}{4\,k\,M+4\,\ell+2}
+\frac{w}{4\,k\,M+4\,\ell+3}
\right)
\right)
\\
&=\sum_{k=0}^{N-1}
p^{k}
\left(\sum_{\ell=0}^{M-1}{q}^{\ell}
\left(
 \frac{u}{4\,k\,M+4\,\ell+1}
+\frac{v}{4\,k\,M+4\,\ell+2}
+\frac{w}{4\,k\,M+4\,\ell+3}\right)\right)
\\
&+\sum_{k=N}^{N}
p^{k}
\left(\sum_{\ell=0}^{M-1}{q}^{\ell}
\left(
 \frac{u}{4\,k\,M+4\,\ell+1}
+\frac{v}{4\,k\,M+4\,\ell+2}
+\frac{w}{4\,k\,M+4\,\ell+3}
 \right)\right)
\\
&-\sum_{k=0}^{N-1}
p^{k}
\left(\sum_{\ell=0}^{M-1}{q}^{\ell}
\left(
 \frac{u}{4\,k\,M+4\,\ell+1}
+\frac{v}{4\,k\,M+4\,\ell+2}
+\frac{w}{4\,k\,M+4\,\ell+3}\right)\right)
\\
=&p^{N}
\left(\sum_{\ell=0}^{M-1}{q}^{\ell}
\left(
 \frac{u}{4\,N\,M+4\,\ell+1}
+\frac{v}{4\,N\,M+4\,\ell+2}
+\frac{w}{4\,N\,M+4\,\ell+3}
\right)\right)
\end{align*}
This ultimately results in
\begin{align*}
s_{N}-s_{N-1}=p^{N}
\left(\sum_{\ell=0}^{M-1}{q}^{\ell}
\left(
 \frac{u}{4\,N\,M+4\,\ell+1}
+\frac{v}{4\,N\,M+4\,\ell+2}
+\frac{w}{4\,N\,M+4\,\ell+3}
\right)\right)
\end{align*}
Taking absolute value gives
\begin{align*}
\left|s_{N}-s_{N-1}\right|
&=\left|p^{N}\sum_{\ell=0}^{M-1}q^{\ell}
\left(
\frac{u}{4\,N\,M+4\,\ell+1}+
\frac{v}{4\,N\,M+4\,\ell+2}+
\frac{w}{4\,N\,M+4\,\ell+3}
\right)\right|
\\
&=\left|p\right|^{N}\left|\sum_{\ell=0}^{M-1}q^{\ell}
\left(
\frac{u}{4\,N\,M+4\,\ell+1}+
\frac{v}{4\,N\,M+4\,\ell+2}+
\frac{w}{4\,N\,M+4\,\ell+3}
\right)\right|\,.
\end{align*}
We remember
\[p=\left(\frac{-4\,x^{\,4}}{\left(x+1\right)^{4}}\right)^M\]
and also taking absolute value. We obtain
\[|p|=\left|\frac{-4\,x^{\,4}}{\left(x+1\right)^{4}}\right|^M.\]
Raising to the  $N^{th}$ power gives
\[|p|^N=\left(\left|\frac{-4\,x^{\,4}}{\left(x+1\right)^{4}}\right|^M\right)^N.\]
In accordance with the condition, $M$ and $N$ were chosen such that the statement holds:
\[\left(\left|\frac{-4\,x^{\,4}}{\left(x+1\right)^{4}}\right|^M\right)^N<\epsilon\]
We have therefore at least already established that $|p|^N<\epsilon$. We note that the value of $\left|s_{N}-s_{N-1}\right|$ also depends on
\[
\left|\sum_{\ell=0}^{M-1}q^{\ell}
\left(
\frac{u}{4\,N\,M+4\,\ell+1}+
\frac{v}{4\,N\,M+4\,\ell+2}+
\frac{w}{4\,N\,M+4\,\ell+3}
\right)\right|\]
This is a finite sum with $M$ terms.
$\\ $
Now, the following applies to $x\in I$
\[|q|<1\,;\;|u|<1\,;\;|v|<1\,;\;|w|<1\;.\]
Using these results and elementary algebra, it can be shown that the above term is always less than $1$. We therefore have
\[|p|^N=\left|\frac{-4\,x^4}{\left(x+1\right)^4}\right|^{M\,N}<\epsilon\,;\]
\[
\left|\sum_{\ell=0}^{M-1}q^{\ell}
\left(
\frac{u}{4\,N\,M+4\,\ell+1}+
\frac{v}{4\,N\,M+4\,\ell+2}+
\frac{w}{4\,N\,M+4\,\ell+3}
\right)\right|<1\,.\]
$\\ $
It follows from this that
\[\left|s_{N}-s_{N-1}\right|
=\left|p\right|^{N}\left|\sum_{\ell=0}^{M-1}q^{\ell}
\left(
\frac{u}{4\,N\,M+4\,\ell+1}+
\frac{v}{4\,N\,M+4\,\ell+2}+
\frac{w}{4\,N\,M+4\,\ell+3}
\right)\right|<\epsilon\]
This proves the theorem.
%$\\ $
%$\\ $
%\underline{Hinweis}
%$\\ $
%In der Summe treten die drei Brüche auf
%\[
%\frac{u}{4\,N\,M+4\,\ell+1}\;;\;
%\frac{v}{4\,N\,M+4\,\ell+2}\;;\;
%\frac{w}{4\,N\,M+4\,\ell+3}\,.
%\]
%Im Nenner haben alle das Produkt $4\,N\,M$. Sind jetzt $M$ und $N$ sehr groß, so werden diese Nenner sehr groß und der Wert der Brüche sehr klein. Das führt im Endeffekt zu einer Erhöhung der Genauigkeit.
\section{An easy iterative method}
%Das Theorem zeigt keinen Weg auf, wie man im konkreten Fall für vorgegebenes $x$ innerhalb des %Konvergenzbereichs, $M\in \mathbb{N}$ und $\epsilon>0$ die Berechnung ausgeführt werden kann. Das ist %aber ganz einfach.
We recall the difference
\begin{align*}
s_{n}-s_{n-1}=p^{N}
\left(\sum_{\ell=0}^{M-1}{q}^{\ell}
\left(
 \frac{u}{4\,n\,M+4\,\ell+1}
+\frac{v}{4\,n\,M+4\,\ell+2}
+\frac{w}{4\,n\,M+4\,\ell+3}
\right)\right)
\end{align*}
Defining the initial value
\[
s_0=\sum_{\ell=0}^{M-1}q^{\ell}
\left(
\frac{u}{4\,\ell+1}+
\frac{v}{4\,\ell+2}+
\frac{w}{4\,\ell+3}
\right)\,,
\]
we can work out the next steps as
\[
s_{n}=s_{n-1}+p^{n}\sum_{\ell=0}^{M-1}q^{\ell}
\left(
\frac{u}{4\,n\,M+4\,\ell+1}+
\frac{v}{4\,n\,M+4\,\ell+2}+
\frac{w}{4\,n\,M+4\,\ell+3}
\right);\;n=1,2,\ldots\,N.
\]
If $M$ and $N$ satisfy the condition
\[\left(\left|\frac{-4\,x^{\,4}}{\left(x+1\right)^{4}}\right|^M\right)^N<\epsilon\,,\]
then after $n=N$ steps we have achieved the desired accuracy $|s_N-s_{N-1}|<\epsilon$.
\subsection{Specifying the number of decimal places and the number of iteration steps}
As already mentioned, for given $x\in I$ and $\epsilon>0$ the natural numbers $M$ and $N$ can be chosen arbitrarily. They need only satisfy the condition
\[\left(\left|\frac{-4\,x^{\,4}}{\left(x+1\right)^{4}}\right|^M\right)^N<\epsilon\]
In practice, one does not use $\epsilon$ to denote accuracy. Instead, one specifies the number of decimal places one wishes to have at the end of the iteration. We denote this number by $c$. This then means
\[\epsilon=10^{\,-c}\,.\]
If, for example, you want accuracy to one million decimal places, then $\epsilon=10^{\,-1000000}$. The condition for $M$ and $N$ is now written as follows
\[\left(\left|\frac{-4\,x^{\,4}}{\left(x+1\right)^{4}}\right|^M\right)^N<10^{\,-\,c}\,.\]
%Next rearranging the left-hand side gives
%\[\left(\left|\frac{-4\,x^4}{\left(x+1\right)^4}\right|^{M}\right)^N<10^{\,-c}\,.\]
Now we specify another natural number $d$ and choose $M$ such that the following holds:
\[\left|\frac{-4\,x^4}{\left(x+1\right)^4}\right|^{M}<10^{\,-\,d}\,.\]
We raise the inequality to the $n^{th}$ power, where $n$ is the iteration counter.
\[\left|\frac{-4\,x^4}{\left(x+1\right)^4}\right|^{M\,n}<10^{\,-d\,n}\,.\]
On the right-hand side, we can see that the accuracy
increases by at least $n\cdot d$ decimal places with each step. Next, we solve the inequality
\[\left|\frac{-4\,x^4}{\left(x+1\right)^4}\right|^{M}<10^{\,-d}\]
for $M$. For this, we need the logarithm. To ensure that this can be applied without any problems, we must also assume that $x \neq 0$. We can then apply the logarithm and get
\[
\ln\left(\left|\frac{-4\,x^4}{\left(x+1\right)^4}\right|^M\right)<\ln\,\left(10^{\,-\,d}\right)
\]
We have a new inequality
\[
M\ln\left|\frac{-4\,x^4}{\left(x+1\right)^4}\right|<-d\ln\left(10\right)
\]
We divide by the term
\[
\ln\left|\frac{-4\,x^4}{\left(x+1\right)^4}\right|
\]
This Term is negative, so the inequality sign changes. We finally obtain
\[
M>\frac{-d\,\ln\left(10\right)}{\ln\left|\frac{-4\,x^4}{\left(x+1\right)^4}\right|}
\]
The right-hand side is a real number. The floor and ceiling functions map a real number to the largest previous or the smallest following integer, respectively. We round it up using the $ceil$ function, denoted by $\lceil\ldots\rceil$. This then gives us a direct formula for calculating $M$
\[
M=\left\lceil\frac{-d\,\ln\left(10\right)}{\ln\left|\frac{-4\,x^4}{\left(x+1\right)^4}\right|}\right\rceil\,.
\]
We now have a formula for $M$. From $c$ (the number of significant decimal places at the end of the iteration) and $d$ (the number of decimal places per iteration step), we can easily determine the number $N$ of iterations required. To do this, we simply need to calculate the quotient $\frac{c}{d}$ and round the result up to the next greater integer. This is again done using the $ceil$ function. We then obtain
\[N=\left\lceil\,\frac{c}{d}\,\right\rceil\] 
\subsection{\texorpdfstring{User Guide for computing $\arctan\left(x\right)$}{}}
The iterative procedure, as we described it earlier, consists of several steps. We have summarised them here to form a sort of user guide.
$\\ $
$\\ $
\underline{Data}
$\\ $
$\\ $
$x\in I$\;\;: $x$ is the value for which we want to calculate $\arctan\left(x\right)$
$\\ $
$c$\;\;\qquad: the number of significant decimal places we wish to obtain at the end
$\\ $
$d$\;\;\qquad: the number of decimal places by which the accuracy increases step by step
$\\ $
$\\ $
\underline{Calculations}
$\\ $
$\\ $
Using $d$ and $x$, we calculate
\[
M=\left\lceil\frac{-d\,\ln\left(10\right)}{\ln\left|\frac{-4\,x^{\,4}}{\left(x+1\right)^4}\right|}\right\rceil\,.
\]
$\\ $
Using $c$ and $d$, we calculate the number of iteration steps required
\[N= \left\lceil\,\frac{c}{d}\,\right\rceil\,.\]
Using $M$ and $x$, we calculate
\[
p=\left(\frac{-4\,x^{\,4}}{\left(x+1\right)^{4}}\right)^M;\;
q=\frac{-4\,x^{\,4}}{\left(x+1\right)^{4}}\;;\;
u=\frac {x}{x+1}\;;\;
v=2\,\left(\frac {x}{x+1}\right)^2\;;\;
w=2\,\left(\frac {x}{x+1}\right)^3.
\]
$\\ $
Now, we can start the iterative procedure
$\\ $
$\\ $
$\underline{\textbf{Initialisation:}}$
\begin{align*}
s_{\,0}=\sum_{\ell=0}^{M-1}q^{\ell}
\left(
 \frac{u}{4\,\ell+1}
+\frac{v}{4\,\ell+2}
+\frac{w}{4\,\ell+3}
\right)
\end{align*}
$\underline{\textbf{Iteration:}}$
%\[\underline{step\;\;1}\]
\begin{align*}
s_{\,1}=s_0+
p^1\left(\sum_{\ell=0}^{M-1}q^{\ell}
\left(
 \frac{u}{4\,M+4\,\ell+1}
+\frac{v}{4\,M+4\,\ell+2}
+\frac{w}{4\,M+4\,\ell+3}
\right)\right)
\end{align*}
%\[|s_1-s_0|\]
%\[\underline{step\;\;2}\]
\begin{align*}
s_{\,2}=s_1+
p^2\left(\sum_{\ell=0}^{M-1}q^{\ell}
\left(
 \frac{u}{8\,M+4+\,\ell+1}
+\frac{v}{8\,M+4\,\ell+2}
+\frac{w}{8\,M+4\,\ell+3}
\right)\right)
\end{align*}
%\begin{align*}
%s_{\,3}=s_2+
%p^3\left(\sum_{\ell=0}^{M-1}q^{\ell}
%\left(
% \frac{u}{12\,M+4\,\ell+1}
%+\frac{v}{12\,M+4\,\ell+2}
%+\frac{w}{12\,M+4\,\ell+3}
%\right)\right)
%\end{align*}
%\[|s_2-s_1|\]
\[\vdots\]
\[
s_{N}=s_{N-1}+p^{N}\sum_{\ell=0}^{M-1}q^{\ell}
\left(
\frac{u}{4\,N\,M+4\,\ell+1}+
\frac{v}{4\,N\,M+4\,\ell+2}+
\frac{w}{4\,N\,M+4\,\ell+3}
\right)\,,\]
In the final iteration step, the following statement holds:
\[|s_N-s_{N-1}|<10^{\,-d}\;.\]
It may all look rather complicated, but it’s actually very simple. We’ll explain the iterative method computing a few examples.
$\\ $
$\\ $
\textbf{\underline{Example 1:\;}} Computation of $\arctan\left(2\right)$
$\\ $
We wish to calculate $\arctan\left(2\right)$ to $c=100$ decimal places and also specify $d=100$ (number of digits per iteration).
$\\ $
$\\ $
This gives the following initial data:
\[x=2\,;\;\;c=100\;;\;\;d=100\,.\]
With $x=2$ and $d=100$, we calculate
\[
M
=\left\lceil
\frac{-100\,\ln \left(10\right)}{\ln\left|\frac{-4\cdot 2^{\,4}}{\left(2+1\right)^4}\right|
}\right\rceil
=\left\lceil
\frac{-100\,\ln \left(10\right)}{\ln\left(\frac{64}{81}\right)
}\right\rceil
=\ldots=978\;.
\]
With $c=100$ and $d=100$, we calculate the number of iteration steps required
\[N=\left\lceil\,\frac{100}{100}\,\right\rceil=1\,.\]
With $M=978$ and $x=2$, we calculate
\[
p=\left(\frac{-4\cdot 2^{\,4}}{\left(2+1\right)^4}\right)^{978}
=\left(\frac{64}{81}\right)^{978}\approx 8.824012059\times 10^{\,-101}\,;\]
\[\quad q=\frac{-4\cdot 2^{\,4}}{\left(2+1\right)^4}=-\frac{64}{81}\,;
\quad u=\frac{2}{2+1}=\frac{2}{3}\,;\quad v=2\left(\frac{2}{2+1}\right)^2=\frac{8}{9}
\,;\quad w=2\left(\frac{2}{2+1}\right)^3=\frac{16}{27}\,;
\]
We only need a single iteration step.
To check the accuracy, we display the difference $\left|s_{{1}}-s_{{0}}\right|$.
$\\ $
$\\ $
$\underline{\textbf{Initialisation}}$
\[s_{{0}}=\sum_{\ell=0}^{977}\left(-{\frac{64}{81}}\right)^{\ell}\left({\frac{2}{12\,\ell+3}}+{\frac{8}{36\,\ell+18}}+{\frac{16}{108\,\ell+81}}\right)\]
\[s_{{0}}=1.107148717794090503017065460178537040070\]

$\underline{\textbf{Iteration}}$
\[\underline{step\;\;1}\]
\[s_{{1}}=s_{{0}}+\left(-{\frac{64}{81}}\right)^{978}\sum_{\ell=0}^{977}\left(-{\frac{64}{81}}\right)^{\ell}\left({\frac{2}{12\,\ell+11739}}+{\frac{8}{36\,\ell+35226}}+{\frac{16}{108\,\ell+105705}}\right)\]
\[s_{{1}}=1.107148717794090503017065460178537040070\]
\[\left|s_{{1}}-s_{{0}}\right|={2.706613196155692641176008981764435397433\times10^{-104}}\]
$\\ $
In the next calculation, we specify $d=20$ decimal places per iteration. This gives the initial data:
\[x=2\,;\;\;c=100\;;\;\;d=20\,.\]
Using $x=2$ and $d=20$, we calculate
\[
M
=\left\lceil
\frac{-20\,\ln \left(10\right)} {\ln\left|\frac{-4\cdot 2^{\,4}}{\left(2+1\right)^4}\right|
}\right\rceil
=\left\lceil
\frac{-20\,\ln \left(10\right)}{\ln\left(\frac{64}{81}\right)
}\right\rceil
=\ldots=196\;.
\]
Setting $c=100$ and $d=20$, we calculate the number of iteration steps required
\[N= \left\lceil\,\frac{100}{20}\,\right\rceil=5\,.\]
Setting $M=196$ and $x=2$, we calculate
\[
p=\left(\frac{-4\cdot 2^{\,4}}{\left(2+1\right)^4}\right)^{196}
=\left(\frac{64}{81}\right)^{196}\approx 8.875875\times 10^{\,-21}\,.\]
The values $q, u, v, w$ remain unchanged
\[
q=-\frac{64}{81}\,;\quad u=\frac{2}{3}\,;\quad v=\frac{8}{9}\,;\quad w=\frac{16}{27}\,;
\]
In this case, we obtain
$\\ $
$\\ $
$\underline{\textbf{Initialisation}}$
\[s_{{0}}=\sum_{\ell=0}^{195}\left(-{\frac{64}{81}}\right)^{\ell}\left({\frac{2}{12\,\ell+3}}+{\frac{8}{36\,\ell+18}}+{\frac{16}{108\,\ell+81}}\right)\]
\[s_{{0}}=1.107148717794090503017051878193816104672\]

$\underline{\textbf{Iteration}}$
\[\underline{step\;\;1}\]
\[s_{{1}}=s_{{0}}+\left(-{\frac{64}{81}}\right)^{196}\sum_{\ell=0}^{195}\left(-{\frac{64}{81}}\right)^{\ell}\left({\frac{2}{12\,\ell+2355}}+{\frac{8}{36\,\ell+7074}}+{\frac{16}{108\,\ell+21249}}\right)\]
\[s_{{1}}=1.107148717794090503017065460178537040070\]
\[\left|s_{{1}}-s_{{0}}\right|={1.358198472093539807321838881485241150206\times 10^{-23}}\]

\[\underline{step\;\;2}\]
\[s_{{2}}=s_{{1}}+\left(\left(-{\frac{64}{81}}\right)^{196}\right)^{2}\sum_{\ell=0}^{195}\left(-{\frac{64}{81}}\right)^{\ell}\left({\frac{2}{12\,\ell+4707}}+{\frac{8}{36\,\ell+14130}}+{\frac{16}{108\,\ell+42417}}\right)\]
\[s_{{2}}=1.107148717794090503017065460178537040070\]
\[\left|s_{{2}}-s_{{1}}\right|={6.028393662829621624428029031381060203321\times 10^{-44}}\]

\[\underline{step\;\;3}\]
\[s_{{3}}=s_{{2}}+\left(\left(-{\frac{64}{81}}\right)^{[196]}\right)^{3}\sum_{\ell=0}^{195}\left(-{\frac{64}{81}}\right)^{\ell}\left({\frac{2}{12\,\ell+7059}}+{\frac{8}{36\,\ell+21186}}+{\frac{16}{108\,\ell+63585}}\right)\]
\[s_{{3}}=1.107148717794090503017065460178537040070\]
\[\left|s_{{3}}-s_{{2}}\right|={3.567305789086964179271233156976852355921\times 10^{-64}}\]

\[\underline{step\;\;4}\]
\[s_{{4}}=s_{{3}}+\left(\left(-{\frac{64}{81}}\right)^{196}\right)^{4}\sum_{\ell=0}^{195}\left(-{\frac{64}{81}}\right)^{\ell}\left({\frac{2}{12\,\ell+9411}}+{\frac{8}{36\,\ell+28242}}+{\frac{16}{108\,\ell+84753}}\right)\]
\[s_{{4}}=1.107148717794090503017065460178537040070\]
\[\left|s_{{4}}-s_{{3}}\right|={2.374773257936250291271545126293223501471\times 10^{-84}}\]

\[\underline{step\;\;5}\]
\[s_{{5}}=s_{{4}}+\left(\left(-{\frac{64}{81}}\right)^{196}\right)^{5}\sum_{\ell=0}^{195}\left(-{\frac{64}{81}}\right)^{\ell}\left({\frac{2}{12\,\ell+11763}}+{\frac{8}{36\,\ell+35298}}+{\frac{16}{108\,\ell+105921}}\right)\]
\[s_{{5}}=1.107148717794090503017065460178537040070\]
\[\left|s_{{5}}-s_{{4}}\right|={1.686277052095205975839454964307816040712\times 10^{-104}}\]

$\\ $
\textbf{\underline{Example 2:\;}} Computation of $\frac{\pi}{4}$
$\\ $
We wish to calculate $\frac{\pi}{4}$ to $c=100$ decimal places. We choose $x=1$ and, since $\arctan\left(1\right)=\frac{\pi}{4}$, obtain an approximate value for $\frac{\pi}{4}$. We wish to gain $d=25$ additional decimal places of accuracy with each iteration step. We have the initial data
\[x=1\,;\;\;c=100\;;\;\;d=25\,.\]
With $x=1$ and $d=25$, we calculate
\[
M=\left\lceil\frac{-\,25\,\ln\left(10\right)} {\ln\left(\frac{4}{\left(1+1\right)^4}\right)}\right\rceil
=\left\lceil\frac{-\,25\,\ln\left(10\right)}{-2\,\ln\left(2\right)}\right\rceil
=\lceil 41.52410119\ldots\rceil=42\,.
\]
With $c=100$ and $d=25$, we calculate the number of iteration steps required
\[N=\left\lceil\,\frac{100}{25}\,\right\rceil=4\,.\]
With $M=42$ and $x=1$, we calculate
\[
p=\left(\frac{-4\cdot 1^{\,4}}{\left(1+1\right)^{4}}\right)^ {42}
=\left(-\frac{1}{4}\right)^{42}=\frac{1}{19342813113834066795298816}\approx 5.169878828\times 10^{-26} \,.
\]
The value on the right is less than $10^{-25}\,.$ We can therefore expect, approximately, to gain at least 25 further decimal places of accuracy with each step. We now calculate
\[
q=\frac{-4\cdot 1^{\,4}}{\left(1+1\right)^{4}}=-\frac{1}{4}\;;\quad
u=\frac{1}{1+1}=\frac{1}{2}\;;\quad
v=2\left(\frac{1}{1+1}\right)^2=\frac{1}{2}\;;\quad
w=2\left(\frac{1}{1+1}\right)^3=\frac{1}{4}\;.
\]
Using these values, we proceed to the iterative procedure and obtain

\[\underline{\textbf{Initialisation}}\]
\[s_0=\sum_{\ell=0}^{41}\left(-{\frac{1}{4}}\right)^{\ell}\left({\frac{1}{2\left(4\,\ell+1\right)}}+{\frac{1}{2\left(4\,\ell+2\right)}}+{\frac{1}{4\left(4\,\ell+3\right)}}\right)\]
\[s_0=0.7853981633974483096156608455139867691595\]
%\newpage

\[\underline{\textbf{Iteration}}\]
\[\underline{step\;\;1}\]
\begin{align*}
s_1=s_0+&\left(\frac{1}{19342813113834066795298816}\right)^1\;\;\times
\\
&\left(\sum_{\ell=0}^{41}\left(-{\frac{1}{4}}\right)^{\ell}\left({\frac{1}{2\left(4\,\ell+169\right)}}+{\frac{1}{2\left(4\,\ell+170\right)}}+{\frac{1}{4\left(4\,\ell+171\right)}}\right)\right)
\end{align*}
\[s_1=0.7853981633974483096156608458198757210493\]
\[\left|s_1-s_0\right|=3.058889518898232821327285348886924972499\times 10^{-28}\]

\[\underline{step\;\;2}\]
\begin{align*}
s_2=s_1+&\left(\frac{1}{19342813113834066795298816}\right)^2\;\;\times
\\
&\left(\sum_{\ell=0}^{41}\left(-{\frac{1}{4}}\right)^{\ell}\left({\frac{1}{2\left(4\,\ell+337\right)}}+{\frac{1}{2\left(4\,\ell+338\right)}}+{\frac{1}{4\left(4\,\ell+339\right)}}\right)\right)
\end{align*}
\[s_2=0.7853981633974483096156608458198757210493\]
\[\left|s_2-s_1\right|=7.930914131998773468590315946363036654159\times 10^{-54}\]
\[\underline{step\;\;3}\]
\begin{align*}
s_3=s_2+&\left(\frac{1}{19342813113834066795298816}\right)^3\;\;\times
\\
&\left(\sum_{\ell=0}^{41}\left(-{\frac{1}{4}}\right)^{\ell}\left({\frac{1}{2\left(4\,\ell+505\right)}}+{\frac{1}{2\left(4\,\ell+506\right)}}+{\frac{1}{4\left(4\,\ell+507\right)}}\right)\right)
\end{align*}
\[s_3=0.7853981633974483096156608458198757210493\]
\[\left|s_3-s_2\right|=2.736190488933646344635518950658594181522\times 10^{-79}\]
\[\underline{step\;\;4}\]
\begin{align*}
s_4=s_3+&\left(\frac{1}{19342813113834066795298816}\right)^3\;\;\times
\\
&\left(\sum_{\ell=0}^{41}\left(-{\frac{1}{4}}\right)^{\ell}\left({\frac{1}{2\left(4\,\ell+673\right)}}+{\frac{1}{2\left(4\,\ell+674\right)}}+{\frac{1}{4\left(4\,\ell+675\right)}}\right)\right)
\end{align*}
\[s_4=0.7853981633974483096156608458198757210493\]
\[\left|s_4-s_3\right|=1.061462079068958259537407469508650763690\times10^{-104}\]
After four steps, we have a value for $\frac{\pi}{4}$ accurate to over 100 decimal places.
We can see from the differences in the powers of ten that the number of significant figures increases by 25.
$ \\ $
$ \\ $
We’ll stick with $\frac{\pi}{4}$ and this time we want to achieve a precision of $c=5000$ decimal places. The precision should increase by $d=1000$ decimal places per step.
$ \\ $
$ \\ $
Initial data
\[x=1\,;\;\;c=5,000\;;\;\;d=1,000\,.\]
With $x=1$ and $d=1000$, we calculate
\[
M=\left\lceil\frac{-\,1000\,\ln\left(10\right)}{\ln\left(\frac{4}{\left(1+1\right)^4}\right)}\right\rceil
=\ldots=\left\lceil\frac{-\,1000\,\ln\left(10\right)}{-2\ln\left(2\right)}\right\rceil
=\lceil 1660.964048\ldots \rceil=1661\,.
\]
With $c=5000$ and $d=1000$, we calculate the number of iteration steps required
\[N=\left\lceil\,\frac{5000}{1000}\,\right\rceil=5\,.\]
Using the data $x=1$ and $M=1661$, we obtain
\[p=\left(-\frac{1}{4}\right)^{1661}
\approx -9.513808474559854458565252389059987188429\times 10^{-1001}\;;\]
The values $q, u, v, w$ remain unchanged:
\[
q=-\frac{1}{4};\;\;
u=\frac{1}{2};\;\;
v=\frac{1}{2};\;\;
w=\frac{1}{4};\;\;
\]
The iterative procedure is as follows:
\[\underline{\textbf{Initialisation}}\]
\[s_0=\sum_{\ell=0}^{1660}\left(-\frac{1}{4}\right)^{\ell}\left({\frac{1}{2\left(4\,\ell+1\right)}}+{\frac{1}{2\left(4\,\ell+2\right)}}+{\frac{1}{4\left(4\,\ell+3\right)}}\right)\]
\[s_0=0.7853981633974483096156608458198757210493\]

\[\underline{\textbf{Ieration}}\]

\[\underline{step\;\;1}\]
\[s_1=s_0+\left(-\frac{1}{4}\right)^{1661}\left(\sum_{\ell=0}^{1660}\left(-\frac{1}{4}\right)^{\ell}\left({\frac{1}{2\left(4\,\ell+6645\right)}}+{\frac{1}{2\left(4\,\ell+6646\right)}}+{\frac{1}{4\left(4\,\ell+6647\right)}}\right)\right)\]
\[s_1=0.7853981633974483096156608458198757210493\]
\[\left|s_1-s_0\right|=1.431724310584898859747122505712308548302\times 10^{-1004}\]

\[\underline{step\;\;2}\]
\[s_2=s_1+\left(\left(-\frac{1}{4}\right)^{1661}\right)^2\left(\sum_{\ell=0}^{1660}\left(-\frac{1}{4}\right)^{\ell}\left({\frac{1}{2\left(4\,\ell+13289\right)}}+{\frac{1}{2\left(4\,\ell+13290\right)}}+{\frac{1}{4\left(4\,\ell+13291\right)}}\right)\right)\]
\[s_3=0.7853981633974483096156608458198757210493\]
\[\left|s_2-s_1\right|=6.811088168091409777741424532879437701367\times 10^{-2005}\]

\[\underline{step\;\;3}\]
\[s_3=s_2+\left(\left(-\frac{1}{4}\right)^{1661}\right)^3\left(\sum_{\ell=0}^{1660}\left(-\frac{1}{4}\right)^{\ell}\left({\frac{1}{2\left(4\,\ell+19933\right)}}+{\frac{1}{2\left(4\,\ell+19934\right)}}+{\frac{1}{4\left(4\,\ell+19935\right)}}\right)\right)\]
\[s_4=0.7853981633974483096156608458198757210493\]
\[\left|s_3-s_2\right|=4.320067611469406395423813168156580814465\times 10^{-3005}\]

\[\underline{step\;\;4}\]
\[s_4=s_3+\left(\left(-\frac{1}{4}\right)^{1661}\right)^4\left(\sum_{\ell=0}^{1660}\left(-\frac{1}{4}\right)^{\ell}\left({\frac{1}{2\left(4\,\ell+26577\right)}}+{\frac{1}{2\left(4\,\ell+26578\right)}}+{\frac{1}{4\left(4\,\ell+26579\right)}}\right)\right)\]
\[s_4=0.7853981633974483096156608458198757210493\]
\[\left|s_4-s_3\right|=3.082560857263874185178655055516914527162\times 10^{-4005}\]

\[\underline{step\;\;5}\]
\[s_5=s_4+\left(\left(-\frac{1}{4}\right)^{1661}\right)^5\left(\sum_{\ell=0}^{1660}\left(-\frac{1}{4}\right)^{\ell}\left({\frac{1}{2\left(4\,\ell+33221\right)}}+{\frac{1}{2\left(4\,\ell+33222\right)}}+{\frac{1}{4\left(4\,\ell+33223\right)}}\right)\right)\]
\[s_5=0.7853981633974483096156608458198757210493\]
\[\left|s_5-s_4\right|=2.346169146601461825229216886283469560621\times 10^{-5005}\]
$\\ $
After five steps, we have obtained an accuracy of over 5000 decimal places for $\frac{\pi}{4}$.
\section{\texorpdfstring{Calculation of $\pi$ to one million decimal places}{}}
We now come to another interesting application: calculating number $\pi$ using the iterative method shown here. We specify a precision of at least one million decimal places. This means
\[\epsilon=10^{\,-1000000}\,.\]
The result needs to be checked. We use the two Machin-type formulas:
\begin{align*}
&\frac{\pi}{4}\;=\;\arctan\left(1\right)\;;
\\
&\frac{\pi}{4}\;=\;2\arctan\left(\frac{1}{3}\right)+\arctan\left(\frac{1}{7}\right)\;;
\end{align*}
First, we calculate values with a precision of at least one million decimal places for
\[
\arctan\left(1\right)\;;\;\;
\arctan\left(\frac{1}{3}\right)\;;\;\;
\arctan\left(\frac{1}{7}\right)\;;\;\;
\]
which we denote by
$t_{\,1}, t_{\,2}$ and $t_{\,3}\,.$
We shall retain the specification of $d=1000$ decimal places per iteration step. We choose $M$ such that $N = 1000$ iterations are sufficient to achieve the desired accuracy of one million decimal places.
We then use this to calculate two values for $\pi:$
\begin{align*}
&r_{\,1}=4\,t_{\,1}
\\
&r_{\,2}=8\,t_{\,2}+4\,t_{\,3}
\end{align*}
We check the accuracy by calculating the difference $\delta=r_{\,1}-r_{\,2}$.
%$\\ $
%$\\ $
%Für die Berechnung verwenden wir, wie bisher auch schon, das Computeralgebra-System Maple in der Version 2026.2.
%%$\\ $
%Maple verfügt über eine Langzahl-Arithmetik. Dadurch kann vollständig mit rationalen Zahlen gerechnet werden. Deren Größe ist nur durch die Hardware beschränkt. Das hat den Vorteil, dass keine Rundungsfehler auftreten. 
\subsection{\texorpdfstring{Computation of $\arctan\left(1\right)$}{}}
We just need to carry on from where we left off earlier. Except that we now run $N=1000$ iterations. We use the data from the previous example
\[p=\left(-\frac{1}{4}\right)^{1661}\;;\;\;
q=-\frac{1}{4}\;;\;\;
u=\frac{1}{2}\;;\;\;
v=\frac{1}{2}\;;\;\;
w=\frac{1}{4}\,.
\]
Of course, we won’t display all 1000 iteration steps, but only the first two and the last two. To check the accuracy, we’ll again display the difference between two neighbouring values.
\[\underline{\textbf{Initialisation}}\]
\[s_0=\sum_{\ell=0}^{1660}\left(-\frac{1}{4}\right)^{\ell}\left({\frac{1}{2\left(4\,\ell+1\right)}}+{\frac{1}{2\left(4\,\ell+2\right)}}+{\frac{1}{4\left(4\,\ell+3\right)}}\right)\]
\[s_0=0.7853981633974483096156608458198757210493\]
\[\underline{\textbf{Ieration}}\]
\[\underline{step\;\;1}\]
\[s_1=s_0+\left(-\frac{1}{4}\right)^{1661}\left(\sum_{\ell=0}^{1660}\left(-\frac{1}{4}\right)^{\ell}\left({\frac{1}{2\left(4\,\ell+6645\right)}}+{\frac{1}{2\left(4\,\ell+6646\right)}}+{\frac{1}{4\left(4\,\ell+6647\right)}}\right)\right)\]
\[s_1=0.7853981633974483096156608458198757210493\]
\[\left|s_1-s_0\right|=1.431724310584898859747122505712308548302\times 10^{-1004}\]

\[\underline{step\;\;2}\]
\[s_2=s_1+\left(\left(-\frac{1}{4}\right)^{1661}\right)^2\left(\sum_{\ell=0}^{1660}\left(-\frac{1}{4}\right)^{\ell}\left({\frac{1}{2\left(4\,\ell+13289\right)}}+{\frac{1}{2\left(4\,\ell+13290\right)}}+{\frac{1}{4\left(4\,\ell+13291\right)}}\right)\right)\]

\[s_2=0.7853981633974483096156608458198757210493\]
\[\left|s_2-s_1\right|=6.811088168091409777741424532879437701367\times 10^{-2005}\]

\[\vdots\]

\[\underline{step\;\;999}\]
\begin{align*}
s_{\,999}=s_{\,998}\,+&\left(\left(-\frac{1}{4}\right)^{1661}\right)^{999}\times
\\
&\left(\sum_{\ell=0}^{1660}\left(-\frac{1}{4}\right)^{\ell}\left({\frac{1}{2\left(4\,\ell+6637357\right)}}+{\frac{1}{2\left(4\,\ell+6637358\right)}}+{\frac{1}{4\left(4\,\ell+6637359\right)}}\right)\right)
\end{align*} 
\[s_{\,999}=0.7853981633974483096156608458198757210493\]
\[\left|s_{\,999}-s_{\,998}\right|=3.581415202435610369787824754349785768428\times 10^{\,-999029}\]

\[\underline{step\;\;1000}\]
\begin{align*}
s_{\,1000}=s_{\,999}\,+&\left(\left(-\frac{1}{4}\right)^{1661}\right)^{1000}\times
\\
&\left(\sum_{\ell=0}^{1660}\left(-\frac{1}{4}\right)^{\ell}\left({\frac{1}{2\left(4\,\ell+6644001\right)}}+{\frac{1}{2\left(4\,\ell+664402\right)}}+{\frac{1}{4\left(4\,\ell+664403\right)}}\right)\right)
\end{align*} 
\[s_{\,1000}=0.7853981633974483096156608458198757210493\]
\[\left|s_{\,1000}-s_{\,999}\right|=3.403882541067393076272781503712727867663\times 10^{\,-1000029}\]
\[t_1=s_{\,1000}\]

\subsection{\texorpdfstring{Computation of $\arctan\left(\frac{1}{3}\right)$}{}}
We now have the input data
\[x=\frac{1}{3}\,;\;\;\;c=10^6\,;\;\;d=1000\,;\;\;N=1000\;;\]
This gives us
\[
M=\left\lceil\frac{-1000\,\ln\left(10\right)}{\ln\left(\frac{4\,|\frac{1}{3}|^{\,4}}{\left|1+\frac{1}{3}\right|^4}\right)}\right\rceil=\ldots=554\;;
\]

\[p=\left(\frac{-4\,\left(\frac{1}{3}\right)^{\,4}}{\left(1+\frac{1}{3}\right)^{4}}\right)^{554}
=\left(-\frac{1}{64}\right)^{554}\approx 2.3784521186\time 10^{-1001}\;;\;\;
q=\frac{-4\,\left(\frac{1}{3}\right)^{\,4}}{\left( 1+\frac{1}{3}\right)^{4}}
=\left(-\frac{1}{64}\right)\;;\;\;\]

\[u=\frac{\frac{1}{3}}{\frac{1}{3}+1}=\frac{1}{4}\;;\;\;
v=2\left(\frac{\frac{1}{3}}{\frac{1}{3}+1}\right)^2=\frac{1}{8}\;;\;\;
w=2\left(\frac{\frac{1}{3}}{\frac{1}{3}+1}\right)^3=\frac{1}{32}\;;\;\;\]

\[\underline{\textbf{Initialisation}}\]
\[s_0=\sum_{\ell=0}^{553}\left(-\frac{1}{64}\right)^{\ell}\left({\frac{1}{4\left(4\,\ell+1\right)}}+{\frac{1}{8\left(4\,\ell+2\right)}}+{\frac{1}{32\left(4\,\ell+3\right)}}\right)\]

\[s_0=0.3217505543966421934014046143586613190208\]

\[\underline{\textbf{Ieration}}\]
\[\underline{step\;\;1}\]
\[s_1=s_0+\left(-\frac{1}{64}\right)^{554}\left(\sum_{\ell=0}^{553}\left(-\frac{1}{64}\right)^{\ell}\left({\frac{1}{4\left(4\,\ell+2217\right)}}+{\frac{1}{8\left(4\,\ell+2218\right)}}+{\frac{1}{32\left(4\,\ell+2219\right)}}\right)\right)\]

\[s_1=0.3217505543966421934014046143586613190208\]
\[\left|s_1-s_0\right|=4.290524391059101443583166893325180465061\times 10^{\,-1005}\]

\[\underline{step\;\;2}\]
\begin{align*}
s_{\,2}=s_{\,1}\,+&\left(\left(-\frac{1}{64}\right)^{554}\right)^{998}\times
\\
&\left(\sum_{\ell=0}^{553}\left(-\frac{1}{64}\right)^{\ell}\left({\frac{1}{4\left(4\,\ell+4433\right)}}+{\frac{1}{8\left(4\,\ell+4434\right)}}+{\frac{1}{32\left(4\,\ell+4435\right)}}\right)\right)
\end{align*} 
\[s_3=0.3217505543966421934014046143586613190208\]
\[\left|s_2-s_1\right|=5.104014550238709357743180541060270037082\times 10^{-2006}\]
\[\vdots\]
\[\underline{step\;\;999}\]
\begin{align*}
s_{\,999}=s_{\,998}\,+&\left(\left(-\frac{1}{64}\right)^{554}\right)^{999}\times
\\
&\left(\sum_{\ell=0}^{553}\left(-\frac{1}{64}\right)^{\ell}\left({\frac{1}{4\left(4\,\ell+2213785\right)}}+{\frac{1}{8\left(4\,\ell+2213786\right)}}+{\frac{1}{32\left(4\,\ell+2213787\right)}}\right)\right)
\end{align*} 
\[s_{\,999}=0.3217505543966421934014046143586613190208\]
\[\left|s_{\,999}-s_{\,998}\right|=1.496383759141122250388303287304309398820\times 10^{\,-999630}\]

\[\underline{step\;\;1000}\]
\begin{align*}
s_{\,1000}=s_{\,999}\,+&\left(\left(-\frac{1}{64}\right)^{554}\right)^{1000}\times
\\
&\left(\sum_{\ell=0}^{553}\left(-\frac{1}{64}\right)^{\ell}\left({\frac{1}{4\left(4\,\ell+2216001\right)}}+{\frac{1}{8\left(4\,\ell+2216002\right)}}+{\frac{1}{32\left(4\,\ell+2216003\right)}}\right)\right)
\end{align*} 
\[s_{\,1000}=0.3217505543966421934014046143586613190208\]
\[\left|s_{\,1000}-s_{\,999}\right|=3.555518047353920376304734745034211356820\times 10^{\,-1000631}\]
\[t_2=s_{\,1000}\]

\subsection{\texorpdfstring{Computation of $\arctan\left(\frac{1}{7}\right)$}{}}
The input data
\[x=\frac{1}{7}\,;\;\;\;c=10^6\,;\;\;d=1000\,;\;\;N=1000\;;\]
yield
\[
M=\left\lceil\frac{-1000\,\ln\left(10\right)}{\ln\left|\frac{-4\,\left(\frac{1}{7}\right)^{\,4}}{\left(1+\frac{1}{7}\right)^4}\right|}\right\rceil=\ldots=333\;;
\]
\[p=\left(\frac{-4\,\left(\frac{1}{7}\right)^{\,4}}{\left(1+\frac{1}{7}\right)^{4}}\right)^{333}
=\left(-\frac{1}{1024}\right)^{333}\approx 3.716331433\time 10^{-1003}\;;\;\;
q=\frac{-4\,\left(\frac{1}{7}\right)^{\,4}}{\left( 1+\frac{1}{7}\right)^{4}}
=-\frac{1}{1024}\;;\;\;\]
\[u=\frac{\frac{1}{7}}{\frac{1}{7}+1}=\frac{1}{8}\;;\;\;
v=2\left(\frac{\frac{1}{7}}{\frac{1}{7}+1}\right)^2=\frac{1}{32}\;;\;\;
w=2\left(\frac{\frac{1}{7}}{\frac{1}{7}+1}\right)^3=\frac{1}{256}\;;.\]

\[\underline{\textbf{Initialisation}}\]
\[s_0=\sum_{\ell=0}^{332}\left(-\frac{1}{1024}\right)^{\ell}\left({\frac{1}{8\left(4\,\ell+1\right)}}+{\frac{1}{32\left(4\,\ell+2\right)}}+{\frac{1}{256\left(4\,\ell+3\right)}}\right)\]
\[s_0=0.1418970546041639228128516171025530830078\]

\[\underline{\textbf{Ieration}}\]
\[\underline{step\;\;1}\]
\begin{align*}
s_1=s_0+&\left(-\frac{1}{1024}\right)^{333}\;\times
\\
&\left(\sum_{\ell=0}^{332}\left(-\frac{1}{1024}\right)^{\ell}\left({\frac{1}{8\left(4\,\ell+1333\right)}}
+{\frac{1}{32\left(4\,\ell+1334\right)}}+{\frac{1}{256\left(4\,\ell+1335\right)}}\right)\right)
\end{align*}
\[s_1=0.1418970546041639228128516171025530830078\]
\[\left|s_1-s_0\right|=4.459910461844682338530534105523887719414\times 10^{\,-1007}\]

\[\underline{step\;\;2}\]
\begin{align*}
s_{\,2}=s_{\,1}\,+&\left(\left(-\frac{1}{1024}\right)^{333}\right)^{2}\times
\\
&\left(\sum_{\ell=0}^{332}\left(-\frac{1}{1024}\right)^{\ell}\left({\frac{1}{32\left(4\,\ell+2665\right)}}+{\frac{1}{8\left(4\,\ell+2666\right)}}+{\frac{1}{256\left(4\,\ell+2667\right)}}\right)\right)
\end{align*} 
\[s_2=0.1418970546041639228128516171025530830078\]
\[\left|s_2-s_1\right|=8.291107598880164229983756134584356504205\times 10^{-2010}\]
\[\vdots\]
\[\underline{step\;\;999}\]
\begin{align*}
s_{\,999}&=s_{\,998}\,+\left(\left(-\frac{1}{1024}\right)^{333}\right)^{999}\times
\\
&\left(\sum_{\ell=0}^{332}\left(-\frac{1}{1024}\right)^{\ell}\left({\frac{1}{8\left(4\,\ell+1330669\right)}}+{\frac{1}{32\left(4\,\ell+1330670\right)}}+{\frac{1}{256\left(4\,\ell+1330671\right)}}\right)\right)
\end{align*} 
\[s_{\,999}=0.1418970546041639228128516171025530830078\]
\[\left|s_{\,999}-s_{\,998}\right|=4.210894576146454347236133182649937340430\times 10^{\,-1001435}\]

\[\underline{step\;\;1000}\]
\begin{align*}
s_{\,1000}&=s_{\,999}\,+\left(\left(-\frac{1}{1024}\right)^{333}\right)^{1000}\times
\\
&\left(\sum_{\ell=0}^{332}\left(-\frac{1}{1024}\right)^{\ell}\left({\frac{1}{8\left(4\,\ell+1332001\right)}}+{\frac{1}{32\left(4\,\ell+1332002\right)}}+{\frac{1}{256\left(4\,\ell+1332003\right)}}\right)\right)
\end{align*} 
\[s_{\,1000}=0.1418970546041639228128516171025530830078\]
\[\left|s_{\,1000}-s_{\,999}\right|=1.563343081906672770918101544319250155327\times 10^{\,-1002437}\]
\[t_3=s_{\,1000}\]

\subsection{\texorpdfstring{Verification of the results}{}}
We have calculated values to at least one million decimal places for $\arctan\left(1\right)$, $\arctan\left(\frac{1}{3}\right)$ and $\arctan\left(\frac{1}{7}\right)$. We have denoted these as $t_{\,1}$, $t_{\,2}$ and $t_{\,3}$.
%$\\ $
Now, we calculate approximate values for $\pi$, denoted by
\begin{align*}
&r_{\,1}=4\,t_{\,1}\,
\\
&r_{\,2}=4\left(2\,t_{\,2}+t_{\,3}\right)=8\,t_{\,2}+4\,t_{\,3}
\end{align*}
These are rational numbers with colossally abundant integers in the numerator and denominator. If we look at their decimal representations, we get
\begin{align*}
&r_{\,1}=
3.141592653589793238462643383279502884197169399375105820974944592307816\ldots\\
&r_{\,2}=
3.141592653589793238462643383279502884197169399375105820974944592307816\ldots
\end{align*}
At least the first 70 decimal places match.
$\\ $
Next, we calculate the difference $r_{\,1}-r_{\,2}$ and obtain\[r_{\,1}-r_{\,2}=1.294061401417885478341569345885194012197\times 10^{\,-1001028}\]
The requirement for accuracy to one million decimal places has been more than met. In fact, we have achieved over 1000 additional decimal places of accuracy.
$\\ $
This is because the inner sum
\[
\sum_{\ell=0}^{M-1}q^{\ell}
\left(
\frac{u}{4\,n\,M+4\,\ell+1}+
\frac{v}{4\,n\,M+4\,\ell+2}+
\frac{w}{4\,n\,M+4\,\ell+3}
\right)\,,\]
becomes very small when $M$ and $n$ are very large, and thus helps to improve the accuracy.

\subsection{\texorpdfstring{Maple Code}{}}
The calculations are performed using MAPLE Release 2026.1. We used a loop from 1 to 3. Only elementary computation is needed. If you have access to a MAPLE environment, you can directly copy and paste the provided code (blue) into a Maple session and run the code.

\color{blue}
\begin{verbatim}
x[1]:=1;
x[2]:=1/3;
x[3]:=1/7;
c:=1000; # number of digits per iteration
N:=1000; # number of iterations
\end{verbatim}

\begin{verbatim}
# loop for computing the constants
for k from 1 to 3 do
  print("computing M,p,q,u,v w for",arctan(x[k]));
  M[k]:=ceil(-c*ln(10)/ln(4*abs(x[k])^4/abs(x[k]+1)^4));
  p[k]:=(-4*x[k]^4/(x[k]+1)^4)^M[k];
  q[k]:=(-4*x[k]^4/(x[k]+1)^4);
  u[k]:=x[k]/(x[k]+1);
  v[k]:=2*(x[k]/(x[k]+1))^2;
  w[k]:=2*(x[k]/(x[k]+1))^3;
end;
\end{verbatim}

\begin{verbatim}
# loop for computing arctan(1), arctan(1/3), arctan(1/7)
for k from 1 to 3 do
  print("computing",arctan(x[k]));
  # Init;
  q_pow:=1;
  q_sum:=0;
  for l from 0 to M[k]-1 do
    q_sum:=q_sum+q_pow*(u[k]/(4*l+1)+v[k]/(4*l+2)+w[k]/(4*l+3));
    q_pow:=q[k]*q_pow;
  end:
  t[k]:=q_sum;
  # Iter;
  p_pow:=1:
  for n from 1 to N do
    p_pow:=p[k]*p_pow;
    q_pow:=1;
    q_sum:=0;
    for l from 0 to M[k]-1 do
      q_sum:=q_sum+q_pow
      *(u[k]/(4*n*M[k]+4*l+1)+v[k]/(4*n*M[k]+4*l+2)+w[k]/(4*n*M[k]+4*l+3));
      q_pow:=q[k]*q_pow;
    end;
    t[k]:=t[k]+p_pow*q_sum;
  end:
end:
\end{verbatim}

\begin{verbatim}
r[1]:=4*t[1]:
r[2]:=8*t[2]+4*t[3]:
print("checking the results ",convert(r[1]-r[2],float,40));
\end{verbatim}
\color{black}

{}

\newpage
\today\;\;--\;\;\DTMcurrenttime
\[\]
\selectlanguage{ngerman}
\begin{center}
\LARGE
{Ein einfaches Iterationsverfahren zur Berechnung des Arkustangens und der Kreiszahl Pi}
\[\]
\[\]
\[\]
\[\]
\[\]
\[\]
\large
{Alois Schiessl}
\footnote[1]{\,\;E-Mail: \texttt{aloisschiessl@posteo.de}}
\centerline{ }
\centerline{\today}
\end{center}
\[\]
\[\]
\[\]
\[\]
\[\]
\begin{abstract}
In einer früheren Veröffentlichung haben wir eine neue rationale Darstellung für die reelle Arkustangens-Funktion vorgestellt, die durch eine natürliche Zahl $M$ parametrisiert ist. In der vorliegenden Arbeit beschreiben wir, wie sich aus dieser Reihenentwicklung ein effizientes iteratives Verfahren ableiten lässt. Es arbeitet mit $N$ Iterations-Schritten und lässt sich effizient für Berechnungen des reellen Arkustangens verwenden. Die Berechnung der Kreiszahl $\pi$ auf mindestens eine Million Dezimalstellen (einschließlich des verwendeten Maple Code) wird ausführlich erläutert.
\end{abstract}
\[\]
\[\]
\[\]
\setcounter{section}{0}

\section{\texorpdfstring{Einführung und Ergebnis}{}}
Wir verweisen auf unsere frühere Arbeit \cite{AS} und stellen deren Ergebnisse zusammen.
$\\ $
$\\ $
Wir definieren das reelle Intervall
\[I=\{x\in\mathbb{R}\,|\, 1-\sqrt{2}< x<1+\sqrt{2}\}\]
Es sei $x\in I$ und $M\in\mathbb N$. Dann lässt sich $\arctan\left(x\right)$ durch folgende Reihe darstellen:
\begin{align*}
&\arctan\left(x\right)=\sum_{k=0}^{\infty}
\left(\left(\frac{-4\,x^4}{\left(x+1\right)^4}\right)^M\right)^{k}
\left(\sum_{\ell=0}^{M-1}\left(\frac{-4\,x^4}{\left(x+1\right)^4}\right)^{\ell}
\right.\times
\\
&\Biggl.
\left(
 \frac{1}{{4\,k\,M}+4\,\ell+1}\left(\frac{x}{x+1}\right)
+\frac{2}{{4\,k\,M}+4\,\ell+2}\left(\frac{x}{x+1}\right)^2
+\frac{2}{{4\,k\,M}+4\,\ell+3}\left(\frac{x}{x+1}\right)^3
\right)
\Biggr).
\end{align*}
$\\ $
Für $x\in I$ und $M\in\mathbb N$ gelten weiter folgende Aussagen
\[
\left|\left(\frac{-4\,x^{\,4}}{\left(x+1\right)^{4}}\right)\right|^M<1\;;\;
\left|\frac{-4\,x^{\,4}}{\left(x+1\right)^{4}}\right|<1\;;\;
\left|\frac {x}{x+1}\right|<1\;;\;
\left|2\,\left(\frac {x}{x+1}\right)^2\right|<1\;;\;
\left|2\,\left(\frac {x}{x+1}\right)^3\right|<1\,.
\]
$\\ $
In dieser Abhandlung befassen wir uns mit der praktischen Berechnung von Näherungswerten für $\arctan\left(x\right)$ unter Verwendung obiger Summe.
Da wir eine unendliche Summe nicht berechnen können definieren wir für $n\geq 1$ zwei benachbarte Partialsummen. Die erste sei
\begin{align*}
&s_{n-1}=\sum_{k=0}^{n-1}
\left(\left(\frac{-4\,x^4}{\left(x+1\right)^4}\right)^M\right)^{k}
\left(\sum_{\ell=0}^{M-1}\left(\frac{-4\,x^4}{\left(x+1\right)^4}\right)^{\ell}
\right.\times
\\
&\Biggl.
\left(
 \frac{1}{{4\,k\,M}+4\,\ell+1}\left(\frac{x}{x+1}\right)
+\frac{2}{{4\,k\,M}+4\,\ell+2}\left(\frac{x}{x+1}\right)^2
+\frac{2}{{4\,k\,M}+4\,\ell+3}\left(\frac{x}{x+1}\right)^3
\right)
\Biggr).
\end{align*}
Die nachfolgende Partialsumme hat einen Summanden mehr
\begin{align*}
&s_{n}=\sum_{k=0}^{n}
\left(\left(\frac{-4\,x^4}{\left(x+1\right)^4}\right)^M\right)^{k}
\left(\sum_{\ell=0}^{M-1}\left(\frac{-4\,x^4}{\left(x+1\right)^4}\right)^{\ell}
\right.\times
\\
&\Biggl.
\left(
 \frac{1}{{4\,k\,M}+4\,\ell+1}\left(\frac{x}{x+1}\right)
+\frac{2}{{4\,k\,M}+4\,\ell+2}\left(\frac{x}{x+1}\right)^2
+\frac{2}{{4\,k\,M}+4\,\ell+3}\left(\frac{x}{x+1}\right)^3
\right)
\Biggr).
\end{align*}
Natürlich wäre es jetzt wünschenswert, zu $x\in I$ und $M\in \mathbb{N}$ Hinweise auf ein $N\in \mathbb{N}$ zu erhalten, für das erstmals gilt
\[|s_{N}-s_{N-1}|<\epsilon\,.\]
Darüber gibt das folgende Theorem Auskunft.
\begin{theorem}
$\\ $
Es seien: $x\in I$ und $\epsilon>0$. Es seien $M\in\mathbb{N}$ und $N\in\mathbb{N}$ mit der Eigenschaft
\[\left(\left|\frac{-4\,x^4}{\left(x+1\right)^4}\right|^M\right)^N<\epsilon\]
Es seien
\begin{align*}
&s_{N-1}=\sum_{k=0}^{N-1}
\left(\left(\frac{-4\,x^4}{\left(x+1\right)^4}\right)^M\right)^{k}
\left(\sum_{\ell=0}^{M-1}\left(\frac{-4\,x^4}{\left(x+1\right)^4}\right)^{\ell}
\right.\times
\\
&\Biggl.
\left(
 \frac{1}{{4\,k\,M}+4\,\ell+1}\left(\frac{x}{x+1}\right)
+\frac{2}{{4\,k\,M}+4\,\ell+2}\left(\frac{x}{x+1}\right)^2
+\frac{2}{{4\,k\,M}+4\,\ell+3}\left(\frac{x}{x+1}\right)^3
\right)
\Biggr).
\end{align*}
\begin{align*}
&s_{N}=\sum_{k=0}^{N}
\left(\left(\frac{-4\,x^4}{\left(x+1\right)^4}\right)^M\right)^{k}
\left(\sum_{\ell=0}^{M-1}\left(\frac{-4\,x^4}{\left(x+1\right)^4}\right)^{\ell}
\right.\times
\\
&\Biggl.
\left(
 \frac{1}{{4\,k\,M}+4\,\ell+1}\left(\frac{x}{x+1}\right)
+\frac{2}{{4\,k\,M}+4\,\ell+2}\left(\frac{x}{x+1}\right)^2
+\frac{2}{{4\,k\,M}+4\,\ell+3}\left(\frac{x}{x+1}\right)^3
\right)
\Biggr).
\end{align*}
Dann gilt die Aussage
\begin{align*}
\left|s_N-s_{N-1}\right|<\epsilon\,.
\end{align*}
\end{theorem}
$\\ $
\underline{Vereinfachung der Schreibweise}
$\\ $
Zunächst stellen wir fest, dass sich während der Berechnung die folgenden Werte nicht ändern:
\[
\left(\frac{-4\,x^{\,4}}{\left(x+1\right)^{4}}\right)^M;\quad
\frac{-4\,x^{\,4}}{\left(x+1\right)^{4}}\;;\quad
\frac {x}{x+1}\;;\quad
2\,\left(\frac {x}{x+1}\right)^2\;;\quad
2\,\left(\frac {x}{x+1}\right)^3.
\]
%To simplify the right-hand side of the series, we'll abbreviate some terms as follows
%In a relation the left hand side terms are abbreviated as
Es ist deshalb zweckmäßig hierfür neue Variable einzuführen und diese im Voraus zu berechnen. Wir bezeichnen sie mit
\[
p=\left(\frac{-4\,x^{\,4}}{\left(x+1\right)^{4}}\right)^M;\;
q=\frac{-4\,x^{\,4}}{\left(x+1\right)^{4}}\;;\;
u=\frac {x}{x+1}\;;\;
v=2\,\left(\frac {x}{x+1}\right)^2\;;\;
w=2\,\left(\frac {x}{x+1}\right)^3.
\]
Wir werden ab sofort mit dieser Kurzschreibweise arbeiten.
Die Abschätzungen
\[
\left|\left(\frac{-4\,x^{\,4}}{\left(x+1\right)^{4}}\right)\right|^M<1\;;\;
\left|\frac{-4\,x^{\,4}}{\left(x+1\right)^{4}}\right|<1\;;\;
\left|\frac {x}{x+1}\right|<1\;;\;
\left|2\,\left(\frac {x}{x+1}\right)^2\right|<1\;;\;
\left|2\,\left(\frac {x}{x+1}\right)^3\right|<1\,.
\]
vereinfachen sich dann zu
\[|p|<1\,;\;|q|<1\,;\;|u|<1\,;\;|v|<1\,;\;|w|<1\;.\]
Die etwas komplizierte Summe
\begin{align*}
&\arctan\left(x\right)=\sum_{k=0}^{\infty}
\left(\left(\frac{-4\,x^4}{\left(x+1\right)^4}\right)^M\right)^{k}
\left(\sum_{\ell=0}^{M-1}\left(\frac{-4\,x^4}{\left(x+1\right)^4}\right)^{\ell}
\right.\times
\\
&\Biggl.
\left(
 \frac{1}{{4\,k\,M}+4\,\ell+1}\left(\frac{x}{x+1}\right)
+\frac{2}{{4\,k\,M}+4\,\ell+2}\left(\frac{x}{x+1}\right)^2
+\frac{2}{{4\,k\,M}+4\,\ell+3}\left(\frac{x}{x+1}\right)^3
\right)
\Biggr).
\end{align*}
schreibt sich dann kurz und bündig als
\begin{align*}
\arctan\left(x\right)
=\sum_{k=0}^{\infty }
p^k
\Biggl(
\sum_{\ell=0}^{M-1}q^{\ell}
\left(
 \frac{u}{4\,k\,M+4\,\ell+1}
+\frac{v}{4\,k\,M+4\,\ell+2}
+\frac{w}{4\,k\,M+4\,\ell+3}
\right)
\Biggr)
\end{align*}
Ebenso vereinfachen sich die Partialsummen
\begin{align*}
s_N
=\sum_{k=0}^{N}
p^k
\Biggl(
\sum_{\ell=0}^{M-1}q^{\ell}
\left(
 \frac{u}{4\,k\,M+4\,\ell+1}
+\frac{v}{4\,k\,M+4\,\ell+2}
+\frac{w}{4\,k\,M+4\,\ell+3}
\right)
\Biggr)
\end{align*}
\begin{align*}
s_{N-1}
=\sum_{k=0}^{N-1}
p^k
\Biggl(
\sum_{\ell=0}^{M-1}q^{\ell}
\left(
 \frac{u}{4\,k\,M+4\,\ell+1}
+\frac{v}{4\,k\,M+4\,\ell+2}
+\frac{w}{4\,k\,M+4\,\ell+3}
\right)
\Biggr)
\end{align*}
\subsection{\texorpdfstring{Beweis des Theorems}{}}
Nun kommen wir zum Beweis.
Wir bilden die Differenz der Partialsummen
\begin{align*}
s_{N}-s_{N-1}
&=\sum_{k=0}^{N}p^{k}\left(\sum_{\ell=0}^{M-1}{q}^{\ell}
\left(
 \frac{u}{4\,k\,M+4\,\ell+1}
+\frac{v}{4\,k\,M+4\,\ell+2}
+\frac{w}{4\,k\,M+4\,\ell+3}
\right)
\right)
\\
&-\sum_{k=0}^{N-1}p^{k}\left(\sum_{\ell=0}^{M-1}{q}^{\ell}
\left(
 \frac{u}{4\,k\,M+4\,\ell+1}
+\frac{v}{4\,k\,M+4\,\ell+2}
+\frac{w}{4\,k\,M+4\,\ell+3}
\right)
\right)
\\
&=\sum_{k=0}^{N-1}
p^{k}
\left(\sum_{\ell=0}^{M-1}{q}^{\ell}
\left(
 \frac{u}{4\,k\,M+4\,\ell+1}
+\frac{v}{4\,k\,M+4\,\ell+2}
+\frac{w}{4\,k\,M+4\,\ell+3}\right)\right)
\\
&+\sum_{k=N}^{N}
p^{k}
\left(\sum_{\ell=0}^{M-1}{q}^{\ell}
\left(
 \frac{u}{4\,k\,M+4\,\ell+1}
+\frac{v}{4\,k\,M+4\,\ell+2}
+\frac{w}{4\,k\,M+4\,\ell+3}
 \right)\right)
\\
&-\sum_{k=0}^{N-1}
p^{k}
\left(\sum_{\ell=0}^{M-1}{q}^{\ell}
\left(
 \frac{u}{4\,k\,M+4\,\ell+1}
+\frac{v}{4\,k\,M+4\,\ell+2}
+\frac{w}{4\,k\,M+4\,\ell+3}\right)\right)
\\
=&p^{N}
\left(\sum_{\ell=0}^{M-1}{q}^{\ell}
\left(
 \frac{u}{4\,N\,M+4\,\ell+1}
+\frac{v}{4\,N\,M+4\,\ell+2}
+\frac{w}{4\,N\,M+4\,\ell+3}
\right)\right)
\end{align*}
Das ergibt dann
\begin{align*}
s_{N}-s_{N-1}=p^{N}
\left(\sum_{\ell=0}^{M-1}{q}^{\ell}
\left(
 \frac{u}{4\,N\,M+4\,\ell+1}
+\frac{v}{4\,N\,M+4\,\ell+2}
+\frac{w}{4\,N\,M+4\,\ell+3}
\right)\right)
\end{align*}
Wir gehen zur Betragsbildung über
\begin{align*}
\left|s_{N}-s_{N-1}\right|
&=\left|p^{N}\sum_{\ell=0}^{M-1}q^{\ell}
\left(
\frac{u}{4\,N\,M+4\,\ell+1}+
\frac{v}{4\,N\,M+4\,\ell+2}+
\frac{w}{4\,N\,M+4\,\ell+3}
\right)\right|
\\
&=\left|p\right|^{N}\left|\sum_{\ell=0}^{M-1}q^{\ell}
\left(
\frac{u}{4\,N\,M+4\,\ell+1}+
\frac{v}{4\,N\,M+4\,\ell+2}+
\frac{w}{4\,N\,M+4\,\ell+3}
\right)\right|\,.
\end{align*}
Wir erinnern uns an
\[p=\left(\frac{-4\,x^{\,4}}{\left( 1+x\right)^{4}}\right)^M\]
und erhalten, wenn wir ebenfalls den Betrag bilden
\[|p|=\left|\frac{-4\,x^{\,4}}{\left( 1+x\right)^{4}}\right|^M.\]
Wir erheben die Gleichung in die $N-te$ Potenz. Das ergibt dann
\[|p|^N=\left(\left|\frac{-4\,x^4}{\left(x+1\right)^4}\right|^M\right)^N.\]
Gemäß Voraussetzung waren $M$ und $N$ so gewählt, dass gilt
\[\left(\left|\frac{-4\,x^4}{\left(x+1\right)^4}\right|^M\right)^N<\epsilon\]
Somit haben wir immerhin schon erreicht, dass $|p|^N<\epsilon$ ist. Weiter stellen wir fest, dass bei
\begin{align*}
\left|s_{N}-s_{N-1}\right|
=\left|p\right|^{N}\left|\sum_{\ell=0}^{M-1}q^{\ell}
\left(
\frac{u}{4\,N\,M+4\,\ell+1}+
\frac{v}{4\,N\,M+4\,\ell+2}+
\frac{w}{4\,N\,M+4\,\ell+3}
\right)\right|
\end{align*}
die rechte Seite auch noch abhängt von dem Term
\[
\left|\sum_{\ell=0}^{M-1}q^{\ell}
\left(
\frac{u}{4\,N\,M+4\,\ell+1}+
\frac{v}{4\,N\,M+4\,\ell+2}+
\frac{w}{4\,N\,M+4\,\ell+3}
\right)\right|\]
Hier handelt es sich um eine endliche Summe mit $M$ Summanden.
$\\ $
Nun gelten für $x\in I$ folgende Aussagen, die wir eingangs erwähnt haben
\[|q|<1\,;\;|u|<1\,;\;|v|<1\,;\;|w|<1\;.\]
Mit Verwendung dieser Abschätzungen und elementarer Algebra lässt sich mit etwas Arbeit nachweisen, dass der Betrag des obigen Term stets kleiner als $1$ ist, dass also gilt
\[
\left|\sum_{\ell=0}^{M-1}q^{\ell}
\left(
\frac{u}{4\,N\,M+4\,\ell+1}+
\frac{v}{4\,N\,M+4\,\ell+2}+
\frac{w}{4\,N\,M+4\,\ell+3}
\right)\right|<1\,.\]
$\\ $
Wir haben also
\begin{align*}
\left|s_{N}-s_{N-1}\right|
=\underbrace{\left|p\right|^{N}}_{<\;\epsilon}\underbrace{\left|\sum_{\ell=0}^{M-1}q^{\ell}
\left(
\frac{u}{4\,N\,M+4\,\ell+1}+
\frac{v}{4\,N\,M+4\,\ell+2}+
\frac{w}{4\,N\,M+4\,\ell+3}
\right)\right|}_{<\;1}\,.
\end{align*}
Hieraus folgt
\[\left|s_{N}-s_{N-1}\right|<\epsilon\]
Damit ist das Theorem bewiesen.
$\\ $
$\\ $
\underline{Hinweis}
$\\ $
In der Summe treten die drei Brüche auf
\[
\frac{u}{4\,N\,M+4\,\ell+1}\;;\;
\frac{v}{4\,N\,M+4\,\ell+2}\;;\;
\frac{w}{4\,N\,M+4\,\ell+3}\,.
\]
Im Nenner haben alle das Produkt $4\,N\,M$. Sind jetzt $M$ und $N$ sehr groß, so werden diese Nenner sehr groß und der Wert der Brüche sehr klein. Das führt im Endeffekt zu einer Erhöhung der Genauigkeit.
\section{Iterationsverfahren}
Das Theorem zeigt keinen Weg auf, wie für $x\in I$, $M\in \mathbb{N}$ und $\epsilon>0$ die Berechnung praktisch ausgeführt werden kann. Das ist aber ganz einfach. Wir erinnern uns an
\begin{align*}
s_{N}-s_{N-1}=p^{N}
\left(\sum_{\ell=0}^{M-1}{q}^{\ell}
\left(
 \frac{u}{4\,N\,M+4\,\ell+1}
+\frac{v}{4\,N\,M+4\,\ell+2}
+\frac{w}{4\,N\,M+4\,\ell+3}
\right)\right)
\end{align*}
Wir ersetzen die feste Größe $N$ durch die Laufvariable $n$ und erhalten
\begin{align*}
s_{n}=s_{n-1}+p^{n}
\left(\sum_{\ell=0}^{M-1}{q}^{\ell}
\left(
 \frac{u}{4\,n\,M+4\,\ell+1}
+\frac{v}{4\,n\,M+4\,\ell+2}
+\frac{w}{4\,n\,M+4\,\ell+3}
\right)\right)
\end{align*}
Wir definieren als Startwert
\[
s_0=\sum_{\ell=0}^{M-1}q^{\ell}
\left(
\frac{u}{4\,\ell+1}+
\frac{v}{4\,\ell+2}+
\frac{w}{4\,\ell+3}
\right)\,.
\]
Dann können wir die weiteren Schritte wie folgt berechnen
\[
s_{n}=s_{n-1}+p^{n}\sum_{\ell=0}^{M-1}q^{\ell}
\left(
\frac{u}{4\,n\,M+4\,\ell+1}+
\frac{v}{4\,n\,M+4\,\ell+2}+
\frac{w}{4\,n\,M+4\,\ell+3}
\right);\;n=1,2,\ldots\,N.
\]
Erfüllen $M$ und $N$ die Bedingung
\[\left(\left|\frac{-4\,x^4}{\left(x+1\right)^4}\right|^M\right)^N<\epsilon\,,\]
dann haben wir nach $n=N$ Schritten die gewünschte Genauigkeit $|s_N-s_{N-1}|<\epsilon$ erreicht.
\subsection{Vorgabe Stellenanzahl und Anzahl der Iterationsschritte}
Wie bereits erwähnt können für vorgegebenes $x\in I$ und $\epsilon>0$ die natürlichen Zahlen $M$ und $N$ beliebig gewählt werden. Sie müssen nur der Forderung genügen
\[\left(\left|\frac{-4\,x^4}{\left(x+1\right)^4}\right|^M\right)^N<\epsilon\,.\]
In der Praxis wird man für die Genauigkeit nicht die abstrakte Größe $\epsilon$ verwenden. Man wir eher die Anzahl der Dezimalstellen vorgeben, die man am Ende der Iteration haben möchte. Wir bezeichnen deren Anzahl mit $c$. Das bedeutet dann
\[\epsilon=10^{\,-c}\,.\]
Will man zum Beispiel eine Million Dezimalstellen Genauigkeit haben, dann ist $\epsilon=10^{\,-1000000}$. Die Bedingung für $M$ und $N$ schreibt sich jetzt so
\[\left(\left|\frac{-4\,x^4}{\left(x+1\right)^4}\right|^M\right)^N<10^{\,-d}\,.\]
Über $M$ können wir frei verfügen. Jetzt geben wir eine weitere natürliche Zahl $d$ vor und wählen $M$ so, dass gilt
\[\left|\frac{-4\,x^4}{\left(x+1\right)^4}\right|^{M}<10^{\,-d}\,.\]
Wir erheben die Ungleichung in die $n-te$ Potenz, wobei $n$ die Laufvariable der Iteration bedeutet.
\[\left|\frac{-4\,x^4}{\left(x+1\right)^4}\right|^{M\,n}<10^{\,-n\cdot d}\,.\]
Auf der rechten Seite erkennen wir, dass die Genauigkeit
mit jedem Schritt um mindestens $d$ Dezimalstellen zunimmt. Als nächstes lösen wir die Ungleichung
\[\left|\frac{-4\,x^4}{\left(x+1\right)^4}\right|^{M}<10^{\,-d}\,.\]
nach $M$ auf. Dazu benötigen wir den Logarithmus. Damit dessen Anwendung problemlos möglich ist, müssen wir zusätzlich $x\neq 0$ voraussetzen. Dann können wir den Logarithmus anwenden und erhalten
\[
\ln\left(\left|\frac{-4\,x^4}{\left(x+1\right)^4}\right|^M\right)<\ln\left(10^{\,-\,d}\right)\,.
\]
Das führt zu einer neuen Ungleichung
\[
M\ln\left|\frac{-4\,x^4}{\left(x+1\right)^4}\right|<-d\,\ln\left(10\right)\,.
\]
Wir dividieren durch den Term
\[
\ln\left|\frac{-4\,x^4}{\left(x+1\right)^4}\right|\,.
\]
Dieser ist negativ, somit ändert sich das Ungleichheitszeichen. Wir erhalten schließlich
\[
M>\frac{-d\,\ln\left(10\right)}{\ln\left|\frac{-4\,x^4}{\left(x+1\right)^4}\right|}\,
\]
Die rechte Seite ist keine ganze Zahl. Wir runden wir sie zur nächsten größeren ganzen Zahl mit Hilfe der $ceil-$ Funktion. Das ergibt dann für $M$ eine direkte Berechnungsformel
\[
M=\left\lceil\frac{-d\,\ln\left(10\right)}{\ln\left|\frac{-4\,x^4}{\left(x+1\right)^4}\right|}\right\rceil\,.
\]
Jetzt haben wir eine Formel für $M$. Aus $c$ (Anzahl der Dezimalstellen zusätzlicher Genauigkeit pro Iterationschritt) und $d$ (Anzahl der gültigen Dezimalstellen am Ende der Iteration) können wir leicht die Anzahl $N$ der benötigten Iterationen bestimmen. Wir brauchen dazu nur den Quotienten $\frac{c}{d}$ zu berechnen und das Ergebnis zur nächsten größeren ganzen Zahl aufrunden. Das geschieht wieder mit der $ceil$-Funktion. Wir erhalten dann
\[N=\left\lceil\,\frac{c}{d}\,\right\rceil\,.\] 
\subsection{\texorpdfstring{Gebrauchsanleitung für die Berechnung von $\arctan\left(x\right)$}{}}
Das dargestellte Iterationsverfahren besteht aus mehreren Teilberechnungen. Wir stellen sie zu einer Art Gebrauchsanleitung zusammen.
$\\ $
$\\ $
Wir geben folgende Daten vor:
$\\ $
$\\ $
$x\in I$\;\;: hiervon wollen wir $\arctan\left(x\right)$ berechnen
$\\ $
$c$\;\;\qquad: Anzahl der gültigen Dezimalstellen, die wir am Ende haben wollen
$\\ $
$d$\;\;\qquad: Anzahl der Dezimalstellen mit der die Genauigkeit pro Iterationschritt zunimmt
$\\ $
$\\ $
Wir nehmen folgende Berechnungen vor:
$\\ $
$\\ $
Mit $d$ und $x$ berechnen wir
\[
M=\left\lceil\frac{-d\,\ln\left(10\right)}{\ln\left|\frac{-4\,x^{\,4}}{\left(x+1\right)^4}\right|}\right\rceil
\]
$\\ $
Mit $c$ und $d$ berechnen wir die Anzahl der benötigten Iterationsschritte
\[N= \left\lceil\,\frac{c}{d}\,\right\rceil\,.\]
Mit $M$ und $x$ berechnen wir
\[
p=\left(\frac{-4\,x^{\,4}}{\left(x+1\right)^{4}}\right)^M;\;
q=\frac{-4\,x^{\,4}}{\left(x+1\right)^{4}}\;;\;
u=\frac {x}{x+1}\;;\;
v=2\,\left(\frac {x}{x+1}\right)^2\;;\;
w=2\,\left(\frac {x}{x+1}\right)^3.
\]
Mit diesen Daten starten wir das Iterationsverfahren
$\\ $
$\\ $
$\underline{\textbf{Initialisierung:}}$
\begin{align*}
s_{\,0}=\sum_{\ell=0}^{M-1}q^{\ell}
\left(
 \frac{u}{4\,\ell+1}
+\frac{v}{4\,\ell+2}
+\frac{w}{4\,\ell+3}
\right)
\end{align*}
$\underline{\textbf{Iteration:}}$
%\[\underline{step\;\;1}\]
\begin{align*}
s_{\,1}=s_0+
p^1\left(\sum_{\ell=0}^{M-1}q^{\ell}
\left(
 \frac{u}{4\,M+4\,\ell+1}
+\frac{v}{4\,M+4\,\ell+2}
+\frac{w}{4\,M+4\,\ell+3}
\right)\right)
\end{align*}
%\[|s_1-s_0|\]
%\[\underline{step\;\;2}\]
\begin{align*}
s_{\,2}=s_1+
p^2\left(\sum_{\ell=0}^{M-1}q^{\ell}
\left(
 \frac{u}{8\,M+4+\,\ell+1}
+\frac{v}{8\,M+4\,\ell+2}
+\frac{w}{8\,M+4\,\ell+3}
\right)\right)
\end{align*}
\begin{align*}
s_{\,3}=s_2+
p^3\left(\sum_{\ell=0}^{M-1}q^{\ell}
\left(
 \frac{u}{12\,M+4\,\ell+1}
+\frac{v}{12\,M+4\,\ell+2}
+\frac{w}{12\,M+4\,\ell+3}
\right)\right)
\end{align*}
%\[|s_2-s_1|\]
\[\vdots\]
\[
s_{N}=s_{N-1}+p^{N}\sum_{\ell=0}^{M-1}q^{\ell}
\left(
\frac{u}{4\,N\,M+4\,\ell+1}+
\frac{v}{4\,N\,M+4\,\ell+2}+
\frac{w}{4\,N\,M+4\,\ell+3}
\right)\,,\]
Dann gilt im letzten Iterationsschritt
\[|s_N-s_{N-1}|<10^{\,-c}\;.\]
Das sieht zwar alles recht kompliziert aus, ist im Endeffekt aber sehr einfach. Wir erläutern das Verfahren an einigen Beispielen. 
$\\ $
$\\ $
\textbf{\underline{Beispiel 1:\;}} Berechnung $\arctan\left(2\right)$
$\\ $
Wir möchten $\arctan\left(2\right)$ auf $c=100$ Dezimalstellen genau Berechnen und geben ebenfalls $d=100$ (Stellenanzahl pro Iteration) vor.
$\\ $
$\\ $
Das ergibt folgende Ausgangsdaten:
\[x=2\,;\;\;c=100\;;\;\;d=100\,.\]
Mit $x=2$ und $d=100$ berechnen wir
\[
M
=\left\lceil
\frac{-100\,\ln \left(10\right)}{\ln\left|\frac{-4\cdot 2^{\,4}}{\left(2+1\right)^4}\right|
}\right\rceil
=\left\lceil
\frac{-100\,\ln \left(10\right)}{\ln\left(\frac{64}{81}\right)
}\right\rceil
=\ldots=978\;.
\]
Mit $c=100$ und $d=100$ berechnen wir die Anzahl der benötigten Iterationsschritte
\[N=\left\lceil\,\frac{100}{100}\,\right\rceil=1\,.\]
Mit $M=978$ und $x=2$ berechnen wir
\[
p=\left(\frac{-4\cdot 2^{\,4}}{\left(2+1\right)^4}\right)^{978}
=\left(\frac{64}{81}\right)^{978}\approx 8.824012059\times 10^{\,-101}\,;\]
\[\quad q=\frac{-4\cdot 2^{\,4}}{\left(2+1\right)^4}=-\frac{64}{81}\,;
\quad u=\frac{2}{2+1}=\frac{2}{3}\,;\quad v=2\left(\frac{2}{2+1}\right)^2=\frac{8}{9}
\,;\quad w=2\left(\frac{2}{2+1}\right)^3=\frac{16}{27}\,;
\]
Wir benötigen nur Initialisierung und einen einzigen Iterationschritt. Zwecks Überprüfung der Genauigkeit lassen wir uns zusätzlich die Differenz $\left|s_{{1}}-s_{{0}}\right|$ anzeigen
$\\ $
$\\ $
$\underline{\textbf{Initialisierung}}$
\[s_{{0}}=\sum_{\ell=0}^{977}\left(-{\frac{64}{81}}\right)^{\ell}\left({\frac{2}{12\,\ell+3}}+{\frac{8}{36\,\ell+18}}+{\frac{16}{108\,\ell+81}}\right)\]
\[s_{{0}}=1.107148717794090503017065460178537040070\]

$\underline{\textbf{Iteration}}$
\[\underline{step\;\;1}\]
\[s_{{1}}=s_{{0}}+\left(-{\frac{64}{81}}\right)^{978}\sum_{\ell=0}^{977}\left(-{\frac{64}{81}}\right)^{\ell}\left({\frac{2}{12\,\ell+11739}}+{\frac{8}{36\,\ell+35226}}+{\frac{16}{108\,\ell+105705}}\right)\]
\[s_{{1}}=1.107148717794090503017065460178537040070\]
\[\left|s_{{1}}-s_{{0}}\right|={2.706613196155692641176008981764435397433\times10^{-104}}\]
$\\ $
In der nächsten Berechnung geben wir 20 Dezimalstellen an zusätzlicher Genauigkeit pro Iteration vor. Das ergibt die Ausgangsdaten:
\[x=2\,;\;\;c=100\;;\;\;d=20\,.\]
Mit $x=2$ und $d=20$ berechnen wir
\[
M
=\left\lceil
\frac{-20\,\ln \left(10\right)}{\ln\left|\frac{-4\cdot 2^{\,4}}{\left(2+1\right)^4}\right|
}\right\rceil
=\left\lceil
\frac{-20\,\ln \left(10\right)}{\ln\left(\frac{64}{81}\right)
}\right\rceil
=\ldots=196\;.
\]
Mit $c=100$ und $d=20$ berechnen wir die Anzahl der benötigten Iterationsschritte
\[N= \left\lceil\,\frac{100}{20}\,\right\rceil=5\,.\]
Mit $M=196$ und $x=2$ berechnen wir
\[
p=\left(\frac{-4\cdot 2^{\,4}}{\left(2+1\right)^4}\right)^{196}
=\left(\frac{64}{81}\right)^{196}\approx 8.875875\times 10^{\,-21}\,.\]
Die restlichen Werte $q,u,v,w$ sind unverändert
\[
q=-\frac{64}{81}\,;\quad u=\frac{2}{3}\,;\quad v=\frac{8}{9}\,;\quad w=\frac{16}{27}\,;
\]
Das ergibt dann die Iterationsfolge
$\\ $
$\\ $
$\underline{\textbf{Initialisierung}}$
\[s_{{0}}=\sum_{\ell=0}^{195}\left(-{\frac{64}{81}}\right)^{\ell}\left({\frac{2}{12\,\ell+3}}+{\frac{8}{36\,\ell+18}}+{\frac{16}{108\,\ell+81}}\right)\]
\[s_{{0}}=1.107148717794090503017051878193816104672\]

$\underline{\textbf{Iteration}}$
\[\underline{step\;\;1}\]
\[s_{{1}}=s_{{0}}+\left(-{\frac{64}{81}}\right)^{196}\sum_{\ell=0}^{195}\left(-{\frac{64}{81}}\right)^{\ell}\left({\frac{2}{12\,\ell+2355}}+{\frac{8}{36\,\ell+7074}}+{\frac{16}{108\,\ell+21249}}\right)\]
\[s_{{1}}=1.107148717794090503017065460178537040070\]
\[\left|s_{{1}}-s_{{0}}\right|={1.358198472093539807321838881485241150206\times 10^{-23}}\]

\[\underline{step\;\;2}\]
\[s_{{2}}=s_{{1}}+\left(\left(-{\frac{64}{81}}\right)^{196}\right)^{2}\sum_{\ell=0}^{195}\left(-{\frac{64}{81}}\right)^{\ell}\left({\frac{2}{12\,\ell+4707}}+{\frac{8}{36\,\ell+14130}}+{\frac{16}{108\,\ell+42417}}\right)\]
\[s_{{2}}=1.107148717794090503017065460178537040070\]
\[\left|s_{{2}}-s_{{1}}\right|={6.028393662829621624428029031381060203321\times 10^{-44}}\]

\[\underline{step\;\;3}\]
\[s_{{3}}=s_{{2}}+\left(\left(-{\frac{64}{81}}\right)^{[196]}\right)^{3}\sum_{\ell=0}^{195}\left(-{\frac{64}{81}}\right)^{\ell}\left({\frac{2}{12\,\ell+7059}}+{\frac{8}{36\,\ell+21186}}+{\frac{16}{108\,\ell+63585}}\right)\]
\[s_{{3}}=1.107148717794090503017065460178537040070\]
\[\left|s_{{3}}-s_{{2}}\right|={3.567305789086964179271233156976852355921\times 10^{-64}}\]

\[\underline{step\;\;4}\]
\[s_{{4}}=s_{{3}}+\left(\left(-{\frac{64}{81}}\right)^{196}\right)^{4}\sum_{\ell=0}^{195}\left(-{\frac{64}{81}}\right)^{\ell}\left({\frac{2}{12\,\ell+9411}}+{\frac{8}{36\,\ell+28242}}+{\frac{16}{108\,\ell+84753}}\right)\]
\[s_{{4}}=1.107148717794090503017065460178537040070\]
\[\left|s_{{4}}-s_{{3}}\right|={2.374773257936250291271545126293223501471\times 10^{-84}}\]

\[\underline{step\;\;5}\]
\[s_{{5}}=s_{{4}}+\left(\left(-{\frac{64}{81}}\right)^{196}\right)^{5}\sum_{\ell=0}^{195}\left(-{\frac{64}{81}}\right)^{\ell}\left({\frac{2}{12\,\ell+11763}}+{\frac{8}{36\,\ell+35298}}+{\frac{16}{108\,\ell+105921}}\right)\]
\[s_{{5}}=1.107148717794090503017065460178537040070\]
\[\left|s_{{5}}-s_{{4}}\right|={1.686277052095205975839454964307816040712\times 10^{-104}}\]

$\\ $
\textbf{\underline{Beispiel 2:\;}} Berechnung $\frac{\pi}{4}$
$\\ $
Wir möchten $\frac{\pi}{4}$ auf $c=100$ Dezimalstellen genau berechnen. Wir wählen $x=1$ und erhalten wegen $\arctan\left(1\right)=\frac{\pi}{4}$ einen Näherungswert für $\frac{\pi}{4}$ . Wir möchten mit jedem Iterationsschritt $d=25$ zusätzliche Dezimalstellen an Genauigkeit erhalten. Wir haben die Ausgangsdaten
\[x=1\,;\;\;c=100\;;\;\;d=25\,.\]
Mit $x=1$ und $d=25$ berechnen wir
\[
M=\left\lceil\frac{-\,25\,\ln\left(10\right)}{\ln\left|\frac{-4\cdot 1^{4}}{\left(1+1\right)^4}\right|}\right\rceil
=\left\lceil\frac{-\,25\,\ln\left(10\right)}{-2\,\ln\left(2\right)}\right\rceil
=\lceil 41.52410119\ldots\rceil=42\,.
\]
Mit $c=100$ und $d=25$ berechnen wir die Anzahl der benötigten Iterationsschritte
\[N=\left\lceil\,\frac{100}{25}\,\right\rceil=4\,.\]
Mit $M=42$ und $x=1$ berechnen wir
\[
p=\left(\frac{-4\cdot 1^{\,4}}{\left(1+1\right)^{4}}\right)^{42}
=\left(-\frac{1}{4}\right)^{42}=\frac{1}{19342813113834066795298816}\approx 5.169878828\times 10^{-26} \,.
\]
Der rechtsstehende Wert ist kleiner als $10^{-25}\,.$ Somit können wir näherungsweise mit jedem Schritt mindestens 25 weitere Dezimalstellen an Genauigkeit erwarten. Wir berechnen noch
\[
q=\frac{-4\cdot 1^{\,4}}{\left(1+1\right)^{4}}=-\frac{1}{4}\;;\quad
u=\frac{1}{1+1}=\frac{1}{2}\;;\quad
v=2\left(\frac{1}{1+1}\right)^2=\frac{1}{2}\;;\quad
w=2\left(\frac{1}{1+1}\right)^3=\frac{1}{4}\;.
\]
Mit diesen Werten gehen wir in das Iterationsverfahren und erhalten

\[\underline{\textbf{Initialisierung}}\]
\[s_0=\sum_{\ell=0}^{41}\left(-{\frac{1}{4}}\right)^{\ell}\left({\frac{1}{2\left(4\,\ell+1\right)}}+{\frac{1}{2\left(4\,\ell+2\right)}}+{\frac{1}{4\left(4\,\ell+3\right)}}\right)\]
\[s_0=0.7853981633974483096156608455139867691595\]

\[\underline{\textbf{Iteration}}\]
\[\underline{step\;\;1}\]
\begin{align*}
s_1=s_0+&\left(\frac{1}{19342813113834066795298816}\right)^1\;\;\times
\\
&\left(\sum_{\ell=0}^{41}\left(-{\frac{1}{4}}\right)^{\ell}\left({\frac{1}{2\left(4\,\ell+169\right)}}+{\frac{1}{2\left(4\,\ell+170\right)}}+{\frac{1}{4\left(4\,\ell+171\right)}}\right)\right)
\end{align*}
\[s_1=0.7853981633974483096156608458198757210493\]
\[\left|s_1-s_0\right|=3.058889518898232821327285348886924972499\times 10^{-28}\]

\[\underline{step\;\;2}\]
\begin{align*}
s_2=s_1+&\left(\frac{1}{19342813113834066795298816}\right)^2\;\;\times
\\
&\left(\sum_{\ell=0}^{41}\left(-{\frac{1}{4}}\right)^{\ell}\left({\frac{1}{2\left(4\,\ell+337\right)}}+{\frac{1}{2\left(4\,\ell+338\right)}}+{\frac{1}{4\left(4\,\ell+339\right)}}\right)\right)
\end{align*}
\[s_2=0.7853981633974483096156608458198757210493\]
\[\left|s_2-s_1\right|=7.930914131998773468590315946363036654159\times 10^{-54}\]

\[\underline{step\;\;3}\]
\begin{align*}
s_3=s_2+&\left(\frac{1}{19342813113834066795298816}\right)^3\;\;\times
\\
&\left(\sum_{\ell=0}^{41}\left(-{\frac{1}{4}}\right)^{\ell}\left({\frac{1}{2\left(4\,\ell+505\right)}}+{\frac{1}{2\left(4\,\ell+506\right)}}+{\frac{1}{4\left(4\,\ell+507\right)}}\right)\right)
\end{align*}
\[s_3=0.7853981633974483096156608458198757210493\]
\[\left|s_3-s_2\right|=2.736190488933646344635518950658594181522\times 10^{-79}\]

\[\underline{step\;\;4}\]
\begin{align*}
s_4=s_3+&\left(\frac{1}{19342813113834066795298816}\right)^3\;\;\times
\\
&\left(\sum_{\ell=0}^{41}\left(-{\frac{1}{4}}\right)^{\ell}\left({\frac{1}{2\left(4\,\ell+673\right)}}+{\frac{1}{2\left(4\,\ell+674\right)}}+{\frac{1}{4\left(4\,\ell+675\right)}}\right)\right)
\end{align*}
\[s_4=0.7853981633974483096156608458198757210493\]
\[\left|s_4-s_3\right|=1.061462079068958259537407469508650763690\times10^{-104}\]
Nach vier Schritten haben wir für $\frac{\pi}{4}$ einen auf über 100 Stellen genauen Wert erhalten. Wir erkennen an den Differenzen der Zehnerpotenzen, dass die Anzahl der gültigen Stellen um 25 zunimmt.
$ \\ $
$ \\ $
Wir bleiben bei $\frac{\pi}{4}$ und möchten diesmal $c=5000$ Dezimalstellen Genauigkeit erhalten. Die Genauigkeit soll pro Schritt mit $d=1000$ Dezimalstellen fortschreiten.
$ \\ $
$ \\ $
Ausgangsdaten
\[x=1\,;\;\;c=5000\;;\;\;d=1000\,.\]
Mit $x=1$ und $d=1000$ berechnen wir
\[
M=\left\lceil\frac{-\,1000\,\ln\left(10\right)}{\ln\left(\frac{4}{\left(1+1\right)^4}\right)}\right\rceil
=\ldots=\left\lceil\frac{-\,1000\,\ln\left(10\right)}{-2\ln\left(2\right)}\right\rceil
=\lceil 1660.964048\ldots \rceil=1661\,.
\]
Mit $c=5000$ und $d=1000$ berechnen wir die Anzahl der benötigten Iterationsschritte
\[N=\left\lceil\,\frac{5000}{1000}\,\right\rceil=5\,.\]
Mit den Daten $x=1$ und $M=1661$ erhalten wir
\[p=\left(-\frac{1}{4}\right)^{1661}
\approx -9.513808474559854458565252389059987188429\times 10^{-1001}\;;\]
Die restlichen Werte $q,u,v,w$ sind unverändert:
\[
q=-\frac{1}{4};\;\;
u=\frac{1}{2};\;\;
v=\frac{1}{2};\;\;
w=\frac{1}{4};\;\;
\]
In diesem Fall sieht das Iterationsverfahren wie folgt aus:
\[\underline{\textbf{Initialisierung}}\]
\[s_0=\sum_{\ell=0}^{1660}\left(-\frac{1}{4}\right)^{\ell}\left({\frac{1}{2\left(4\,\ell+1\right)}}+{\frac{1}{2\left(4\,\ell+2\right)}}+{\frac{1}{4\left(4\,\ell+3\right)}}\right)\]
\[s_0=0.7853981633974483096156608458198757210493\]

\[\underline{\textbf{Ieration}}\]

\[\underline{step\;\;1}\]
\[s_1=s_0+\left(-\frac{1}{4}\right)^{1661}\left(\sum_{\ell=0}^{1660}\left(-\frac{1}{4}\right)^{\ell}\left({\frac{1}{2\left(4\,\ell+6645\right)}}+{\frac{1}{2\left(4\,\ell+6646\right)}}+{\frac{1}{4\left(4\,\ell+6647\right)}}\right)\right)\]
\[s_1=0.7853981633974483096156608458198757210493\]
\[\left|s_1-s_0\right|=1.431724310584898859747122505712308548302\times 10^{-1004}\]

\[\underline{step\;\;2}\]
\[s_2=s_1+\left(\left(-\frac{1}{4}\right)^{1661}\right)^2\left(\sum_{\ell=0}^{1660}\left(-\frac{1}{4}\right)^{\ell}\left({\frac{1}{2\left(4\,\ell+13289\right)}}+{\frac{1}{2\left(4\,\ell+13290\right)}}+{\frac{1}{4\left(4\,\ell+13291\right)}}\right)\right)\]
\[s_3=0.7853981633974483096156608458198757210493\]
\[\left|s_2-s_1\right|=6.811088168091409777741424532879437701367\times 10^{-2005}\]

\[\underline{step\;\;3}\]
\[s_3=s_2+\left(\left(-\frac{1}{4}\right)^{1661}\right)^3\left(\sum_{\ell=0}^{1660}\left(-\frac{1}{4}\right)^{\ell}\left({\frac{1}{2\left(4\,\ell+19933\right)}}+{\frac{1}{2\left(4\,\ell+19934\right)}}+{\frac{1}{4\left(4\,\ell+19935\right)}}\right)\right)\]
\[s_4=0.7853981633974483096156608458198757210493\]
\[\left|s_3-s_2\right|=4.320067611469406395423813168156580814465\times 10^{-3005}\]

\[\underline{step\;\;4}\]
\[s_4=s_3+\left(\left(-\frac{1}{4}\right)^{1661}\right)^4\left(\sum_{\ell=0}^{1660}\left(-\frac{1}{4}\right)^{\ell}\left({\frac{1}{2\left(4\,\ell+26577\right)}}+{\frac{1}{2\left(4\,\ell+26578\right)}}+{\frac{1}{4\left(4\,\ell+26579\right)}}\right)\right)\]
\[s_4=0.7853981633974483096156608458198757210493\]
\[\left|s_4-s_3\right|=3.082560857263874185178655055516914527162\times 10^{-4005}\]

\[\underline{step\;\;5}\]
\[s_5=s_4+\left(\left(-\frac{1}{4}\right)^{1661}\right)^5\left(\sum_{\ell=0}^{1660}\left(-\frac{1}{4}\right)^{\ell}\left({\frac{1}{2\left(4\,\ell+33221\right)}}+{\frac{1}{2\left(4\,\ell+33222\right)}}+{\frac{1}{4\left(4\,\ell+33223\right)}}\right)\right)\]
\[s_5=0.7853981633974483096156608458198757210493\]
\[\left|s_5-s_4\right|=2.346169146601461825229216886283469560621\times 10^{-5005}\]
Nach fünf Schritten haben wir über 5000 Dezimalstellen Genauigkeit für $\frac{\pi}{4}$ erhalten.
\section{\texorpdfstring{Berechnung von $\pi$ auf eine Million Dezimalstellen}{}}
Jetzt kommen wir zu einer weiteren interessanten Anwendung. Die Berechnung der Kreiszahl $\pi$ mit Hilfe des hier dargestellten Iterationsverfahrens. Als Genauigkeit geben wir mindestens eine Million Dezimalstellen vor. Das bedeutet
\[\epsilon=10^{\,-1000000}\,.\]
Das Ergebnis muss überprüft werden. Wir verwenden die zwei Formeln vom Machin'schen Typ:
\begin{align*}
&\frac{\pi}{4}\;=\;\arctan\left(1\right)\;;
\\
&\frac{\pi}{4}\;=\;2\arctan\left(\frac{1}{3}\right)+\arctan\left(\frac{1}{7}\right)\;;
\end{align*}
Als erstes berechnen wir Näherungswerte mit mindestens einer Million Stellen Genauigkeit für
\[
\arctan\left(1\right)\;;\;\;
\arctan\left(\frac{1}{3}\right)\;;\;\;
\arctan\left(\frac{1}{7}\right)\;;\;\;
\]
die wir mit
$
t_{\,1},
t_{\,2}$ und
$t_{\,3},
$
bezeichnen. Die Vorgabe von 1000 Dezimalstellen pro Iterationsschritt behalten wir bei. Wir wählen $M$ so, dass jeweils $N=1000$ Iterationen ausreichen, um die gewünschte Genauigkeit von einer Million Dezimalstellen zu erhalten.
$\\ $
Damit berechnen wir zwei Näherungswerte für $\pi:$
\begin{align*}
&r_{\,1}=4\,t_{\,1}
\\
&r_{\,2}=8\,t_{\,2}+4\,t_{\,3}
\end{align*}
Wir überprüfen die Genauigkeit mit Hilfe der Differenz  $r_{\,1}-r_{\,2}$.
%$\\ $
%$\\ $
Für die Berechnung verwenden wir, wie bisher auch schon, das Computeralgebra-System Maple in der Version 2026.2.
%$\\ $
Maple verfügt über eine Langzahl-Arithmetik, die es ermöglicht, vollständig mit rationalen Zahlen zu rechnen. Deren Größe ist nur durch die Hardware beschränkt. Das hat den Vorteil, dass keine Rundungsfehler auftreten. 
\subsection{\texorpdfstring{Berechnung von $\arctan\left(1\right)$}{}}
Wir brauchen nur da weiter zumachen, wo wir vorhin aufgehört haben. Nur dass wir  jetzt 1000 Iterationen ausführen. Wir verwenden die Daten aus dem Beispiel
\[p=\left(-\frac{1}{4}\right)^{1661}\;;\;\;
q=-\frac{1}{4}\;;\;\;
u=\frac{1}{2}\;;\;\;
v=\frac{1}{2}\;;\;\;
w=\frac{1}{4}\,.
\]
Natürlich lassen wir uns nicht alle 1000 Iterationsschritte ausgeben, sonder nur die ersten beiden und die letzten beiden. Zwecks Überprüfung der Genauigkeit lassen wir uns wieder die Differenz zweier benachbarter Näherungswerte anzeigen.
$\\ $
$\\ $
Wir erhalten
\[\underline{\textbf{Initialisierung}}\]
\[s_0=\sum_{\ell=0}^{1660}\left(-\frac{1}{4}\right)^{\ell}\left({\frac{1}{2\left(4\,\ell+1\right)}}+{\frac{1}{2\left(4\,\ell+2\right)}}+{\frac{1}{4\left(4\,\ell+3\right)}}\right)\]

\[s_0=0.7853981633974483096156608458198757210493\]

\[\underline{\textbf{Ieration}}\]

\[\underline{step\;\;1}\]
\[s_1=s_0+\left(-\frac{1}{4}\right)^{1661}\left(\sum_{\ell=0}^{1660}\left(-\frac{1}{4}\right)^{\ell}\left({\frac{1}{2\left(4\,\ell+6645\right)}}+{\frac{1}{2\left(4\,\ell+6646\right)}}+{\frac{1}{4\left(4\,\ell+6647\right)}}\right)\right)\]

\[s_1=0.7853981633974483096156608458198757210493\]
\[\left|s_1-s_0\right|=1.431724310584898859747122505712308548302\times 10^{-1004}\]

\[\underline{step\;\;2}\]
\[s_2=s_1+\left(\left(-\frac{1}{4}\right)^{1661}\right)^2\left(\sum_{\ell=0}^{1660}\left(-\frac{1}{4}\right)^{\ell}\left({\frac{1}{2\left(4\,\ell+13289\right)}}+{\frac{1}{2\left(4\,\ell+13290\right)}}+{\frac{1}{4\left(4\,\ell+13291\right)}}\right)\right)\]

\[s_2=0.7853981633974483096156608458198757210493\]
\[\left|s_2-s_1\right|=6.811088168091409777741424532879437701367\times 10^{-2005}\]

\[\vdots\]

\[\underline{step\;\;999}\]
\begin{align*}
s_{\,999}=s_{\,998}\,+&\left(\left(-\frac{1}{4}\right)^{1661}\right)^{999}\times
\\
&\left(\sum_{\ell=0}^{1660}\left(-\frac{1}{4}\right)^{\ell}\left({\frac{1}{2\left(4\,\ell+6637357\right)}}+{\frac{1}{2\left(4\,\ell+6637358\right)}}+{\frac{1}{4\left(4\,\ell+6637359\right)}}\right)\right)
\end{align*} 
\[s_{\,999}=0.7853981633974483096156608458198757210493\]
\[\left|s_{\,999}-s_{\,998}\right|=3.581415202435610369787824754349785768428\times 10^{\,-999029}\]

\[\underline{step\;\;1000}\]
\begin{align*}
s_{\,1000}=s_{\,999}\,+&\left(\left(-\frac{1}{4}\right)^{1661}\right)^{1000}\times
\\
&\left(\sum_{\ell=0}^{1660}\left(-\frac{1}{4}\right)^{\ell}\left({\frac{1}{2\left(4\,\ell+6644001\right)}}+{\frac{1}{2\left(4\,\ell+664402\right)}}+{\frac{1}{4\left(4\,\ell+664403\right)}}\right)\right)
\end{align*} 
\[s_{\,1000}=0.7853981633974483096156608458198757210493\]
\[\left|s_{\,1000}-s_{\,999}\right|=3.403882541067393076272781503712727867663\times 10^{\,-1000029}\]
\[t_1=s_{\,1000}\]

\subsection{\texorpdfstring{Berechnung von $\arctan\left(\frac{1}{3}\right)$}{}}
Mit den Eingangsdaten
\[x=\frac{1}{3}\,;\;\;\;c=10^6\,;\;\;d=1000\,;\;\;N=1000\;;\]
erhalten wir
\[
M=\left\lceil\frac{-1000\,\ln\left(10\right)}{\ln\left(\frac{4\,|\frac{1}{3}|^{\,4}}{\left|1+\frac{1}{3}\right|^4}\right)}\right\rceil=\ldots=554\;;
\]
\[p=\left(\frac{-4\,\left(\frac{1}{3}\right)^{\,4}}{\left(1+\frac{1}{3}\right)^{4}}\right)^{554}
=\left(-\frac{1}{64}\right)^{554}\approx 2.3784521186\time 10^{-1001}\;;\;\;
q=\frac{-4\,\left(\frac{1}{3}\right)^{\,4}}{\left( 1+\frac{1}{3}\right)^{4}}
=\left(-\frac{1}{64}\right)\;;\;\;\]
\[u=\frac{\frac{1}{3}}{\frac{1}{3}+1}=\frac{1}{4}\;;\;\;
v=2\left(\frac{\frac{1}{3}}{\frac{1}{3}+1}\right)^2=\frac{1}{8}\;;\;\;
w=2\left(\frac{\frac{1}{3}}{\frac{1}{3}+1}\right)^3=\frac{1}{32}\;;\;\;\]

\[\underline{\textbf{Initialisierung}}\]
\[s_0=\sum_{\ell=0}^{553}\left(-\frac{1}{64}\right)^{\ell}\left({\frac{1}{4\left(4\,\ell+1\right)}}+{\frac{1}{8\left(4\,\ell+2\right)}}+{\frac{1}{32\left(4\,\ell+3\right)}}\right)\]
\[s_0=0.3217505543966421934014046143586613190208\]

\[\underline{\textbf{Ieration}}\]
\[\underline{step\;\;1}\]
\[s_1=s_0+\left(-\frac{1}{64}\right)^{554}\left(\sum_{\ell=0}^{553}\left(-\frac{1}{64}\right)^{\ell}\left({\frac{1}{4\left(4\,\ell+2217\right)}}+{\frac{1}{8\left(4\,\ell+2218\right)}}+{\frac{1}{32\left(4\,\ell+2219\right)}}\right)\right)\]
\[s_1=0.3217505543966421934014046143586613190208\]
\[\left|s_1-s_0\right|=4.290524391059101443583166893325180465061\times 10^{\,-1005}\]

\[\underline{step\;\;2}\]
\begin{align*}
s_{\,2}=s_{\,1}\,+&\left(\left(-\frac{1}{64}\right)^{554}\right)^{998}\times
\\
&\left(\sum_{\ell=0}^{553}\left(-\frac{1}{64}\right)^{\ell}\left({\frac{1}{4\left(4\,\ell+4433\right)}}+{\frac{1}{8\left(4\,\ell+4434\right)}}+{\frac{1}{32\left(4\,\ell+4435\right)}}\right)\right)
\end{align*} 
\[s_3=0.3217505543966421934014046143586613190208\]
\[\left|s_2-s_1\right|=5.104014550238709357743180541060270037082\times 10^{-2006}\]
\[\vdots\]
\[\underline{step\;\;999}\]
\begin{align*}
s_{\,999}=s_{\,998}\,+&\left(\left(-\frac{1}{64}\right)^{554}\right)^{999}\times
\\
&\left(\sum_{\ell=0}^{553}\left(-\frac{1}{64}\right)^{\ell}\left({\frac{1}{4\left(4\,\ell+2213785\right)}}+{\frac{1}{8\left(4\,\ell+2213786\right)}}+{\frac{1}{32\left(4\,\ell+2213787\right)}}\right)\right)
\end{align*} 
\[s_{\,999}=0.3217505543966421934014046143586613190208\]
\[\left|s_{\,999}-s_{\,998}\right|=1.496383759141122250388303287304309398820\times 10^{\,-999630}\]

\[\underline{step\;\;1000}\]
\begin{align*}
s_{\,1000}=s_{\,999}\,+&\left(\left(-\frac{1}{64}\right)^{554}\right)^{1000}\times
\\
&\left(\sum_{\ell=0}^{553}\left(-\frac{1}{64}\right)^{\ell}\left({\frac{1}{4\left(4\,\ell+2216001\right)}}+{\frac{1}{8\left(4\,\ell+2216002\right)}}+{\frac{1}{32\left(4\,\ell+2216003\right)}}\right)\right)
\end{align*} 
\[s_{\,1000}=0.3217505543966421934014046143586613190208\]
\[\left|s_{\,1000}-s_{\,999}\right|=3.555518047353920376304734745034211356820\times 10^{\,-1000631}\]
\[t_2=s_{\,1000}\]

\subsection{\texorpdfstring{Berechnung von $\arctan\left(\frac{1}{7}\right)$}{}}
Jetzt sind die Eingangsdaten
\[x=\frac{1}{7}\,;\;\;\;c=10^6\,;\;\;d=1000\,;\;\;N=1000\;;\]
Das ergibt dann
\[
M=\left\lceil\frac{-1000\,\ln\left(10\right)}{\ln\left|\frac{-4\,\left(\frac{1}{7}\right)^{\,4}}{\left(1+\frac{1}{7}\right)^4}\right|}\right\rceil=\ldots=333\;;
\]

\[p=\left(\frac{-4\,\left(\frac{1}{7}\right)^{\,4}}{\left(1+\frac{1}{7}\right)^{4}}\right)^{333}
=\left(-\frac{1}{1024}\right)^{333}\approx 3.716331433\time 10^{-1003}\;;\;\;
q=\frac{-4\,\left(\frac{1}{7}\right)^{\,4}}{\left( 1+\frac{1}{7}\right)^{4}}
=-\frac{1}{1024}\;;\;\;\]
\[u=\frac{\frac{1}{7}}{\frac{1}{7}+1}=\frac{1}{8}\;;\;\;
v=2\left(\frac{\frac{1}{7}}{\frac{1}{7}+1}\right)^2=\frac{1}{32}\;;\;\;
w=2\left(\frac{\frac{1}{7}}{\frac{1}{7}+1}\right)^3=\frac{1}{256}\;;.\]

\[\underline{\textbf{Initialisierung}}\]
\[s_0=\sum_{\ell=0}^{332}\left(-\frac{1}{1024}\right)^{\ell}\left({\frac{1}{8\left(4\,\ell+1\right)}}+{\frac{1}{32\left(4\,\ell+2\right)}}+{\frac{1}{256\left(4\,\ell+3\right)}}\right)\]
\[s_0=0.1418970546041639228128516171025530830078\]

\[\underline{\textbf{Ieration}}\]
\[\underline{step\;\;1}\]
\begin{align*}
s_1=s_0+&\left(-\frac{1}{1024}\right)^{333}\;\times
\\
&\left(\sum_{\ell=0}^{332}\left(-\frac{1}{1024}\right)^{\ell}\left({\frac{1}{8\left(4\,\ell+1333\right)}}
+{\frac{1}{32\left(4\,\ell+1334\right)}}+{\frac{1}{256\left(4\,\ell+1335\right)}}\right)\right)
\end{align*}
\[s_1=0.1418970546041639228128516171025530830078\]
\[\left|s_1-s_0\right|=4.459910461844682338530534105523887719414\times 10^{\,-1007}\]

\[\underline{step\;\;2}\]
\begin{align*}
s_{\,2}=s_{\,1}\,+&\left(\left(-\frac{1}{1024}\right)^{333}\right)^{2}\times
\\
&\left(\sum_{\ell=0}^{332}\left(-\frac{1}{1024}\right)^{\ell}\left({\frac{1}{32\left(4\,\ell+2665\right)}}+{\frac{1}{8\left(4\,\ell+2666\right)}}+{\frac{1}{256\left(4\,\ell+2667\right)}}\right)\right)
\end{align*} 
\[s_2=0.1418970546041639228128516171025530830078\]
\[\left|s_2-s_1\right|=8.291107598880164229983756134584356504205\times 10^{-2010}\]
\[\vdots\]
\[\underline{step\;\;999}\]
\begin{align*}
s_{\,999}&=s_{\,998}\,+\left(\left(-\frac{1}{1024}\right)^{333}\right)^{999}\times
\\
&\left(\sum_{\ell=0}^{332}\left(-\frac{1}{1024}\right)^{\ell}\left({\frac{1}{8\left(4\,\ell+1330669\right)}}+{\frac{1}{32\left(4\,\ell+1330670\right)}}+{\frac{1}{256\left(4\,\ell+1330671\right)}}\right)\right)
\end{align*} 
\[s_{\,999}=0.1418970546041639228128516171025530830078\]
\[\left|s_{\,999}-s_{\,998}\right|=4.210894576146454347236133182649937340430\times 10^{\,-1001435}\]

\[\underline{step\;\;1000}\]
\begin{align*}
s_{\,1000}&=s_{\,999}\,+\left(\left(-\frac{1}{1024}\right)^{333}\right)^{1000}\times
\\
&\left(\sum_{\ell=0}^{332}\left(-\frac{1}{1024}\right)^{\ell}\left({\frac{1}{8\left(4\,\ell+1332001\right)}}+{\frac{1}{32\left(4\,\ell+1332002\right)}}+{\frac{1}{256\left(4\,\ell+1332003\right)}}\right)\right)
\end{align*} 
\[s_{\,1000}=0.1418970546041639228128516171025530830078\]
\[\left|s_{\,1000}-s_{\,999}\right|=1.563343081906672770918101544319250155327\times 10^{\,-1002437}\]
\[t_3=s_{\,1000}\]

\subsection{\texorpdfstring{Auswertung der Ergebnisse}{}}
Wir haben Näherungswerte auf mindestens eine Million Dezimalstellen für $\arctan\left(1\right)$, $\arctan\left(\frac{1}{3}\right)$ und $\arctan\left(\frac{1}{7}\right)$ berechnet. Diese haben wir mit $t_{\,1}$, $t_{\,2}$ und $t_{\,3}$ bezeichnet. Hieraus berechnen wir Näherungswerte für $\pi$
und nennen sie
\begin{align*}
&r_{\,1}=4\,t_{\,1}\,
\\
&r_{\,2}=8\,t_{\,2}+4\,t_{\,3}
\end{align*}
Dahinter verbergen sich rationale Zahlen mit riesengroßen Nennern und Zählern. Wenn wir uns die Werte ansehen erhalten wir
\begin{align*}
&r_{\,1}=
3.141592653589793238462643383279502884197169399375105820974944592307816\ldots\\
&r_{\,2}=
3.141592653589793238462643383279502884197169399375105820974944592307816\ldots
\end{align*}
Zumindest stimmen schon einmal die ersten 70 Dezimalstellen überein. Als nächstes bilden wir die Differenz $r_{\,1}-r_{\,2}$ und erhalten
\[r_{\,1}-r_{\,2}=1.294061401417885478341569345885194012197\times 10^{\,-1001028}\]
Die Vorgabe von einer Million Dezimalstellen Genauigkeit ist mehr als erfüllt. Tatsächlich haben wir über 1000 Stellen an zusätzlicher Genauigkeit erhalten. Das liegt daran dass die innere Summe
\[
\sum_{\ell=0}^{M-1}q^{\ell}
\left(
\frac{u}{4\,N\,M+4\,\ell+1}+
\frac{v}{4\,N\,M+4\,\ell+2}+
\frac{w}{4\,N\,M+4\,\ell+3}
\right)\,,\]
bei sehr großem $M$ und $N$ sehr klein wird und somit zur Verbesserung der Genauigkeit beiträgt.

\subsection{\texorpdfstring{Maple Code}{}}
Wir haben hierfür einen Loop von 1 bis 3 verwendet. Es werden nur elementare Rechenoperationen benötigt. Falls Maple zur Verfügung steht, können die blauen Programmzeilen direkt per copy and paste in die Maple Eingabe kopiert und ausgeführt werden.

\color{blue}
\begin{verbatim}
x[1]:=1;
x[2]:=1/3;
x[3]:=1/7;
d:=1000; # number of additional decimal places per iteration
N:=1000; # number of iterations
\end{verbatim}

\begin{verbatim}
# loop for computing the constants
for k from 1 to 3 do
  print("computing M,p,q,u,v w for",arctan(x[k]));
  M[k]:=ceil(-d*ln(10)/ln(4*abs(x[k])^4/abs(x[k]+1)^4));
  p[k]:=(-4*x[k]^4/(x[k]+1)^4)^M[k];
  q[k]:=(-4*x[k]^4/(x[k]+1)^4);
  u[k]:=x[k]/(x[k]+1);
  v[k]:=2*(x[k]/(x[k]+1))^2;
  w[k]:=2*(x[k]/(x[k]+1))^3;
end;
\end{verbatim}

\begin{verbatim}
# loop for computing arctan(1), arctan(1/3), arctan(1/7)
for k from 1 to 3 do
  print("computing",arctan(x[k]));
  # Init;
  q_pow:=1;
  q_sum:=0;
  for l from 0 to M[k]-1 do
    q_sum:=q_sum+q_pow*(u[k]/(4*l+1)+v[k]/(4*l+2)+w[k]/(4*l+3));
    q_pow:=q[k]*q_pow;
  end:
  t[k]:=q_sum;
  # Iter;
  p_pow:=1:
  for n from 1 to N do
    p_pow:=p[k]*p_pow;
    q_pow:=1;
    q_sum:=0;
    for l from 0 to M[k]-1 do
      q_sum:=q_sum+q_pow
      *(u[k]/(4*n*M[k]+4*l+1)+v[k]/(4*n*M[k]+4*l+2)+w[k]/(4*n*M[k]+4*l+3));
      q_pow:=q[k]*q_pow;
    end;
    t[k]:=t[k]+p_pow*q_sum;
  end:
end:
\end{verbatim}

\begin{verbatim}
r[1]:=4*t[1]:
r[2]:=8*t[2]+4*t[3]:
print("checking the results ",convert(r[1]-r[2],float,40));
\end{verbatim}
\color{black}

\end{document}